\documentclass[11pt,a4paper,reqno]{amsart}
\usepackage{amsmath,amssymb}

\usepackage{graphicx}

\usepackage[hidelinks,bookmarksnumbered,bookmarksdepth=3]{hyperref}
\hypersetup{pdftitle={A uniform bound for normal deviations of torus homeomorphisms},
pdfsubject={Torus homeomorphisms and rotation sets}}
\allowdisplaybreaks[1]
\numberwithin{equation}{section}
\newtheorem{mainthm}{Theorem}
\newtheorem*{maincor}{Corollary}

\newtheorem{prop}{Proposition}[section]
\newtheorem{lem}[prop]{Lemma}

\theoremstyle{remark}
\newtheorem*{remark}{Remark}
\newtheorem*{example}{Example}
\newtheorem*{defn}{Definition}
\newcommand{\A}{\mathbb A}
\newcommand{\dist}{\operatorname{dist}}
\newcommand{\R}{\mathbb R}
\newcommand{\T}{\mathbb T}
\newcommand{\Q}{\mathbb Q}
\newcommand{\Z}{\mathbb Z}
\newcommand{\cP}{\mathcal P}
\newcommand{\cC}{\mathcal C}
\newcommand{\cD}{\mathcal D}
\newcommand{\e}{\varepsilon}
\newcommand{\id}{\mathrm{id}}
\newcommand{\pr}{\operatorname{pr}}
\newcommand{\ind}{\operatorname{ind}}
\newcommand{\conv}{\operatorname{conv}}
\newcommand{\osc}{\operatorname{osc}}
\newcommand{\inter}{\operatorname{int}}

\title[Normal deviations for torus homeomorphisms]{A uniform bound for normal deviations\\ of torus homeomorphisms}
\date{}
\author{Weifeng Jiang$^*$, Zhengxing Lian, Yujun Zhu}
\address{Weifeng Jiang, State Key Laboratory of Mathematical Sciences, Academy of Mathematics and Systems Science, Chinese Academy of Sciences, 100190 Beijing, China}
\email{wfjiang@amss.ac.cn}
\address{Zhengxing Lian, School of Mathematical Sciences, Xiamen University, 361005 Xiamen, China}
\email{lianzx@xmu.edu.cn}
\address{Yujun Zhu, School of Mathematical Sciences, Xiamen University, 361005 Xiamen, China}
\email{yjzhu@xmu.edu.cn}

\thanks{$^*$ Corresponding author.}
\thanks{Supported by the National Natural Science Foundation of China (Nos. 12571206, 12526102, 12471187, 12271509, 12671206).}
\begin{document}
\begin{abstract}
Let $F$ be a lift of a homeomorphism of the two-torus isotopic to the identity.
If $\rho(F)$ is a segment of length $\ell>0$ with endpoint $r$
and unit normal $\nu$, we prove that
\[
 \sup_{n\in\Z,\,z\in\R^2}|\langle F^nz-z-nr,\nu\rangle|
 \le C(1+\ell)(L/\ell)^2,\qquad L=1+\sup_{z\in\R^2}|Fz-z-r|,
\]
where $C$ is absolute. In particular, normal deviations are uniformly
bounded for segments of irrational slope containing no rational point.
Together with a theorem of Passeggi and Sambarino, this bound gives
a proof of the rational case of the Franks--Misiurewicz conjecture.
For $\ell\ge\ell_0>0$, the supremum depends continuously on the map
at irrational slopes. We give an example of discontinuity for a fixed
segment of rational slope.
\end{abstract}
\maketitle

\section{Introduction}\label{sec:intro}

Let $f\colon\T^2\to\T^2$ be a homeomorphism isotopic to the identity
and $F\colon\R^2\to\R^2$ a lift of $f$, where $\T^2=\R^2/\Z^2$.
The rotation set of $F$ is
\[
 \rho(F)=\left\{v\in\R^2:
 \frac{F^{n_j}z_j-z_j}{n_j}\longrightarrow v
 \ \text{for some }z_j\in\R^2,\ n_j\in\mathbb N,\ n_j\to\infty\right\}.
\]
Misiurewicz and Ziemian~\cite{MZ} proved that $\rho(F)$ is compact
and convex. We consider the case of a nondegenerate segment
\[
 \rho(F)=[r,r+\ell e],\qquad \ell>0,\qquad |e|=1.
\]
Let $\nu=e^\perp=(-e_2,e_1)$. Since all rotation vectors have the
same normal component $\langle r,\nu\rangle$, we have
\[
 \frac1n\sup_{z\in\R^2}|\langle F^nz-z-nr,\nu\rangle|
                 \longrightarrow0\qquad\text{as }n\to\infty .
\]
Indeed, the mean displacements are bounded, and every limit along
a sequence of times tending to infinity belongs to $r+\R e$.

Can the normal deviations themselves be bounded independently of
$z$ and $n$? Equivalently, do the points $F^nz-nr$ lie in a strip
about $z+\R e$ of the same width for all $z$?
Kocsard~\cite{K} observed that one expects such a bound for every
nondegenerate rotation segment. As Guih\'eneuf~\cite{Gui} points out,
the question remained open for segments containing no rational point.
We prove the bound in this case without assuming minimality.
Our estimate is independent of the slope.

\subsection*{Rotation sets and deviations}
When $\rho(F)$ has nonempty interior, Le Calvez and Tal~\cite{LCT}
proved that
\[
 \sup_{n\ge1,\,z\in\R^2}\dist(F^nz-z,n\rho(F))<\infty .
\]
For $C^{1+\e}$ diffeomorphisms, Addas-Zanata~\cite{AZ} had obtained
uniform bounds in the outward normal directions to supporting lines
of the rotation set. For a singleton, deviations can be unbounded
in every direction. Koropecki and Tal~\cite{KT} constructed a smooth
area-preserving diffeomorphism with $\rho(F)=\{0\}$ for which almost
every lifted orbit accumulates at infinity in every direction.

For a segment, the difference between the tangential and normal
directions can be seen at each fixed time $n$. The two endpoints
are rotation vectors of invariant probability measures. Integrating
the displacement $F^nz-z$ against these measures gives
\[
 \sup_z\langle F^nz-z,e\rangle
   -\inf_z\langle F^nz-z,e\rangle\ge n\ell
                           \qquad\forall\,n\ge1 .
\]
In the normal direction both integrals equal $n\langle r,\nu\rangle$.
We wish to bound the deviation from this common value.

Suppose that $\rho(F)$ contains a rational point $p/q$, where
$p\in\Z^2$ and $q\ge1$. The lift $F^q-p$ of $f^q$ has rotation set
$q\rho(F)-p$, which contains the origin. A bound for this lift gives
a bound for $F$ by writing $n=jq+s$ with $0\le s<q$.

If the slope is rational, an integral change of coordinates makes
the segment vertical. It then suffices to bound the horizontal
displacement. Bortolatto and Tal~\cite{BT} proved that an iterate
is annular when $f$ is ergodic with respect to Lebesgue measure
and its mean rotation vector lies outside $\Q^2$.
Guelman, Koropecki and Tal~\cite{GKT} proved the horizontal bound
for maps preserving a probability measure of full support.
D\'avalos~\cite{Dav} removed the measure hypothesis.

If the slope is irrational, Le Calvez and Tal~\cite{LCT} showed
that $p/q$ must be an endpoint. Thus $q\rho(F)-p$ has an endpoint
at the origin. Silva Salom\~ao and Tal~\cite{ST} proved the normal
bound in this case. They deduced that the normal deviations are
uniformly bounded whenever $\rho(F)$ is a nondegenerate segment
and $f$ has a periodic point.

\subsection*{Segments without rational points}
Franks and Misiurewicz~\cite{FM} conjectured that a nondegenerate
rotation segment of rational slope must contain a rational point
and that one of irrational slope must have a rational endpoint.
Liu~\cite{Liu} recently proved the assertion for rational slopes.
He also showed that if $\rho(F)$ is disjoint from $\Q^2$, then
so is the entire line $r+\R e$.

Avila announced a smooth minimal counterexample to the assertion
for irrational slopes (see~\cite{K}). Liu~\cite{Liu} describes two
smooth minimal examples constructed jointly with Avila whose rotation
segments lie on lines disjoint from $\Q^2$. One preserves Lebesgue
measure and is weakly mixing with respect to it. Both examples fall
under Kocsard's theorem~\cite{K} on bounded normal deviations for
minimal torus homeomorphisms isotopic to the identity with nonsingleton
rotation set.

For a segment of irrational slope, the absence of rational points
is equivalent to the absence of periodic orbits. Indeed, a periodic
orbit gives $F^qz=z+p$, hence $p/q\in\rho(F)$. Conversely, Jonker
and Zhang~\cite{JZ} proved that every rational point of such a
segment is realized by a periodic orbit. The question is therefore
whether the bound holds for all homeomorphisms with such a segment
and no periodic orbits.

No nonzero integer vector is parallel to a segment of irrational
slope. We cannot take an annular cover in its direction, but we can
use covers in rational directions approximating it.

\subsection*{Main results}
For $k\in\Z$ and $n\ge0$ write
\begin{equation}\label{eq:V}
 V_k(z)=F^kz-z-kr,\qquad
 H_n=\max_{0\le k\le n}\sup_z|\langle V_k(z),\nu\rangle|,
 \qquad L=1+\sup_z|V_1(z)|.
\end{equation}
The number $H_*(f)=\sup_{n\ge1}H_n$ is independent of the endpoint,
the sign of $\nu$ and the lift. Indeed, the endpoints differ by
$\ell e$, and replacing $F$ by $F+p$, $p\in\Z^2$, replaces $r$ by
$r+p$. Negative times give the same bound since
$V_{-k}(z)=-V_k(F^{-k}z)$.

\begin{mainthm}\label{th:normal}
There is an absolute constant $C$ such that, for every lift $F$
as above with $\rho(F)=[r,r+\ell e]$, $\ell>0$ and $|e|=1$,
\[
 H_*(f)=\sup_{k\in\Z,\,z\in\R^2}|\langle F^kz-z-kr,\nu\rangle|
       \le C(1+\ell)\left(\frac{L}{\ell}\right)^2 .
\]
\end{mainthm}

In particular, the normal deviations are uniformly bounded when
the slope is irrational and $\rho(F)\cap\Q^2=\varnothing$.
This answers the question in~\cite{Gui} without any recurrence
or Diophantine hypothesis. For the mean displacements we obtain
\[
 \sup_{z\in\R^2}\dist\!\left(\frac{F^nz-z}{n},r+\R e\right)
 \le \frac{C(1+\ell)}{n}\left(\frac{L}{\ell}\right)^2
 \qquad\forall\,n\ge1.
\]
This estimate concerns the distance to the line containing
$\rho(F)$. It gives no bound on tangential deviations beyond
the endpoints.

For rational slopes we recover Liu's theorem~\cite{Liu} that
$\rho(F)\cap\Q^2\ne\varnothing$. Indeed, if the intersection were
empty, a theorem of Passeggi and Sambarino~\cite{PS} would give
$H_*(f)=\infty$, contrary to Theorem~\ref{th:normal}.

How does the least bound $H_*(f)$ vary with $f$?
For $\ell_0>0$ let $\mathcal S_{\ell_0}$ denote the space of torus
homeomorphisms isotopic to the identity whose rotation segments
have length at least $\ell_0$, with the uniform topology.

\begin{maincor}
The function $H_*\colon\mathcal S_{\ell_0}\to[0,\infty)$ is
continuous at every $f\in\mathcal S_{\ell_0}$ whose rotation
segment has irrational slope.
\end{maincor}

Only the slope at the limit map is required to be irrational.
In fact, for every $\e>0$ there are an integer $n$ and a
neighbourhood $\mathcal U$ of $f$ in $\mathcal S_{\ell_0}$ such that
\[
         0\le H_*(g)-H_n(g)<\e\qquad\forall\,g\in\mathcal U .
\]
For fixed $n$, the function $H_n$ is continuous throughout
$\mathcal S_{\ell_0}$. At a rational slope the supremum need
not be continuous. In Section~\ref{sec:continuity}
we give a smooth family with $\rho(F_t)=[0,1]\times\{0\}$ for
which $H_*(f_0)=0$ and $H_*(f_t)=1/2$ for all sufficiently small
$t>0$.

\subsection*{Outline of the proof}
In Section~\ref{sec:growth} we use Brouwer's translation arc theorem
to compare rescaled orbit segments. We obtain
$X_\gamma=\sup_{n\ge1} H_n/n^\gamma<\infty$ for every $\gamma>0$.

As in Liu's proof~\cite{Liu}, we use invariant measures realizing
the two endpoints of $\rho(F)$. Liu records the relative motion of
two typical orbits in a tree and uses equidistribution of an irrational
circle rotation. In Section~\ref{sec:cyl} we count translates of
crosscuts separating two orbits on an annular cover. For rational
slopes this shows that if $H_n$ were unbounded, it would grow at
least as fast as a positive power of $n$, contrary to the first estimate.

To obtain a bound independent of the slope, we approximate $e$ by
rational directions and choose the times so that the errors are
summable (Section~\ref{sec:finish}). This bounds $X_\gamma$ uniformly
for small $\gamma>0$. Letting $\gamma\to0^+$ gives Theorem~\ref{th:normal}.

\smallskip
\noindent\textbf{Use of AI.} The authors used an AI tool to discuss
parts of the proofs and to revise the exposition. They take
responsibility for the mathematical arguments and the final text.

\section{The endpoint measures}\label{sec:fixed}
We estimate the displacement at each fixed time from the two endpoints of $\rho(F)$.
For $V_k$ as in \eqref{eq:V}, set
\[
 \phi_k(z)=\langle V_k(z),e\rangle,\qquad
 \psi_k(z)=\langle V_k(z),\nu\rangle,\qquad Q=[0,1]^2 .
\]
In this section and in Section~\ref{sec:growth}, $z$ and the lattice
$\Z^2$ are written in the original coordinates. The numbers $\phi_k(z)$
and $\psi_k(z)$ are the components of $V_k(z)$ along $e$ and $\nu$. Each $V_k$ is $\Z^2$-periodic. The endpoint $r+\ell e$ arises as a limit of mean displacements, hence $\ell\le\sup_z|V_1(z)|=L-1$.
For all $i,k\in\Z$,
\begin{equation}\label{eq:cocycle}
 V_{k+i}(z)-V_k(z)=V_i(F^kz),\qquad
 V_{-k}(z)=-V_k(F^{-k}z),\qquad |V_k(z)|\le L|k|.
\end{equation}

\begin{lem}\label{lem:fixed}
For each $i\in\{0,1\}$, there exists an $f$-invariant
probability measure $\mu_i$ such that
\[
    \int_{\T^2}V_n\,d\mu_i=in\ell e
    \qquad\forall\,n\geq1.
\]
In particular,
\begin{equation}\label{eq:hull}
    [0,n\ell e]\subset\conv V_n(Q).
\end{equation}
Moreover,
\begin{equation}\label{eq:extremes}
    \frac{\min_Q\phi_n}{n}\longrightarrow0,
    \qquad
    \frac{\max_Q\phi_n}{n}\longrightarrow\ell,
    \qquad
    \frac{H_n}{n}\longrightarrow0.
\end{equation}
\end{lem}

\begin{proof}
Fix $i\in\{0,1\}$. Choose $n_j\to\infty$ and $z_j\in\R^2$
such that $(F^{n_j}z_j-z_j)/n_j\to r+i\ell e$.
By compactness, the probability measures
$\mu_{i,j}=n_j^{-1}\sum_{k=0}^{n_j-1}\delta_{f^k(\bar z_j)}$,
where $\bar z_j=z_j\bmod\Z^2$, admit a weakly convergent
subsequence with limit $\mu_i$. For every $g\in C(\T^2)$,
\[
    \int(g\circ f-g)\,d\mu_{i,j}
    =\frac{g(f^{n_j}(\bar z_j))-g(\bar z_j)}{n_j}
    \longrightarrow0.
\]
Hence $\mu_i$ is $f$-invariant. Since
$V_n=\sum_{k=0}^{n-1}V_1\circ f^k$, we have
\[
    \int V_n\,d\mu_i
    =n\int V_1\,d\mu_i
    =n\lim_{j\to\infty}
    \left(\frac{F^{n_j}z_j-z_j}{n_j}-r\right)
    =in\ell e.
\]
Both integrals, for $i=0,1$, belong to the compact convex
hull of $V_n(Q)$. This proves \eqref{eq:hull}.

Let $d_n=\max_{z\in Q}\dist(V_n(z)/n,[0,\ell e])$.
By \eqref{eq:cocycle}, the vectors $V_n(z)/n$ are uniformly
bounded, and every accumulation point as $n\to\infty$
belongs to $\rho(F)-r=[0,\ell e]$, even when $z$ varies
with $n$. Thus $d_n\to0$. Projecting onto $e$ and using
\eqref{eq:hull}, we obtain
$-d_n\leq\min_Q\phi_n/n\leq0$ and
$\ell\leq\max_Q\phi_n/n\leq\ell+d_n$.
This proves the first two limits in \eqref{eq:extremes}.

Finally, $\max_Q|\psi_n|\leq nd_n=o(n)$.
Given $\varepsilon>0$, choose $k_0$ such that
$\max_Q|\psi_k|\leq\varepsilon k$ for all $k\geq k_0$.
Then $H_n\leq\max\{H_{k_0},\varepsilon n\}$ for $n\geq k_0$.
It follows that $\limsup_{n\to\infty}H_n/n\leq\varepsilon$.
Since $\varepsilon$ is arbitrary, $H_n/n\to0$.
\end{proof}

\section{Subpolynomial growth of the normal deviations}\label{sec:growth}
We first show that $H_n$ grows more slowly than any positive power
of $n$. In Section~\ref{sec:finish} we use this estimate with
$\gamma$ tending to zero.

\begin{prop}\label{prop:slow}
For every $\gamma>0$,
\begin{equation}\label{eq:slow}
                 \sup_{n\ge1}H_n/n^\gamma<\infty .
\end{equation}
\end{prop}

By \eqref{eq:extremes}, dividing $V_k$ by $N$ makes its normal
component tend uniformly to zero for $0\le k\le N$. We therefore
divide the two components by different quantities. The choice of
scales comes from
\[
 \int\phi_N\,d\mu_1-\int\phi_N\,d\mu_0=\ell N,\qquad
 \max_{0\le k\le N}\max_Q|\psi_k|=H_N .
\]
If \eqref{eq:slow} is false, these scales give limit paths of
horizontal speeds $0$ and $1$ and a path of height $\pm1$ at time $1$.
For each $N$ we join the initial points of two orbits approximating
the paths of speeds $0$ and $1$. A subsegment gives, in the limit,
a family whose first coordinates at time $2$ fill $[1,3/2]$. We shall use
Lemma~\ref{lem:comparison} to show that all paths in this family
coincide. The proof of Proposition~\ref{prop:slow} is completed
in Section~\ref{sub:proofslow}.

\subsection{The family of limit paths}\label{sec:compact}
Fix $\gamma>0$ for which $H_n/n^\gamma$ is unbounded.
Let $\mathcal N$ consist of the integers $N\ge2$ at which this
quotient exceeds all previous values. Then, along $\mathcal N$,
\begin{equation}\label{eq:contr}
 \frac{H_N}{N^\gamma}\longrightarrow\infty,\qquad
 H_k\le (k/N)^\gamma H_N\quad\forall\,1\le k\le N .
\end{equation}
In particular $H_{N-1}<H_N$, so $\max_Q|\psi_N|=H_N$.
For $0<h<1$ and $m=\lceil Nh\rceil$ we have
$H_m/H_N\le(m/N)^\gamma\le(h+1/N)^\gamma$. Hence
\begin{equation}\label{eq:short}
 \limsup_{\substack{N\to\infty\\N\in\mathcal N}}
       \frac{H_{\lceil Nh\rceil}}{H_N}\le h^\gamma,\qquad
 \lim_{h\downarrow0}\limsup_{\substack{N\to\infty\\N\in\mathcal N}}
       \frac{H_{\lceil Nh\rceil}}{H_N}=0 .
\end{equation}

Choose an isotopy $(F_\tau)_{0\le\tau\le1}$ from the identity to
$F$ commuting with integer translations. To do so, lift an isotopy
from the identity to $f$ and, if the lift ends at $F-p$, add
$\tau p$ at time $\tau$. Equivariance follows by continuity since
$F_\tau(z+k)-F_\tau(z)$ is integer valued and equals $k$ at
$\tau=0$. For $j\in\Z$ extend by $F_{j+\tau}=F_\tau\circ F^j$.
Define
\begin{equation}\label{eq:rescale}
 S_Nv=\left(\frac{\langle v,e\rangle}{\ell N},
              \frac{\langle v,\nu\rangle}{H_N}\right),\qquad
 P_{N,z}(t)=S_N(F_{Nt}z-z-Ntr),\quad 0\le t\le2 .
\end{equation}
Thus $P_{N,z}(j/N)=S_NV_j(z)$ and $P_{N,z+k}=P_{N,z}$ for $k\in\Z^2$.
For nonempty compact $E\subset Q$ the families
\[
 \cP_N(E)=\{P_{N,z}:z\in E\},\qquad \cP_N=\cP_N(Q)
\]
are compact in $C([0,2],\R^2)$ by continuity in $z$.

The function $E_\tau(w)=F_\tau w-w-\tau r$ is periodic in $w$,
so $|E_\tau(w)|\le C$ for $0\le\tau\le1$. If $Ns=i+\eta$,
$Nt=j+\tau$ with $0\le\eta,\tau<1$ and $0\le t-s\le h<1$, then
$0\le j-i\le m=\lceil Nh\rceil$ and
\[
 S_N^{-1}\big(P_{N,z}(t)-P_{N,z}(s)\big)
 =V_{j-i}(F^iz)+E_\tau(F^jz)-E_\eta(F^iz).
\]
For $0<T\le2$ it follows that
\begin{equation}\label{eq:mod}
 \omega_{N,T}(h):=\sup_{\substack{z\in Q,\ s,t\in[0,T]\\|t-s|\le h}}
 |P_{N,z}(t)-P_{N,z}(s)|
 \le\frac{Lm+2C}{\ell N}+\frac{H_m+2C}{H_N}.
\end{equation}
By \eqref{eq:short},
$\limsup_{N\in\mathcal N,\,N\to\infty}\omega_{N,T}(h)\le Lh/\ell+h^\gamma$.
Given $\e>0$, choose $h$ so that this bound is less than $\e/2$.
Then $\omega_{N,T}(h)<\e$ for all large $N$. Decreasing $h$ for
the finitely many remaining $N$ by uniform continuity on $Q\times[0,T]$
gives
\[
       \omega_T(h):=\sup_{N\in\mathcal N}\omega_{N,T}(h)
                  \longrightarrow0\quad\text{as }h\downarrow0 .
\]
All paths start at zero. Subdivision into $l$ equal intervals gives
$\|P_{N,z}\|_\infty\le l\omega_2(2/l)$ for any fixed $l$ with
$\omega_2(2/l)<1$. By Arzel\`a--Ascoli,
$\mathcal K=\overline{\bigcup_{N\in\mathcal N}\cP_N}$ is compact.

Passing to a subsequence, we obtain a nonempty compact
$\cP\subset\mathcal K$ such that
\begin{equation}\label{eq:family}
                     d_H(\cP_N,\cP)\longrightarrow0 ,
\end{equation}
where $d_H$ is the Hausdorff distance for the uniform norm.
Indeed, for nonempty compact $D_N\subset\mathcal K$ the functions
$d_N(X)=\dist(X,D_N)$ are uniformly bounded and $1$-Lipschitz.
By Arzel\`a--Ascoli a subsequence converges uniformly to some $d$.
Every limit of points $X_N\in D_N$ belongs to $D=\{d=0\}$.
Compactness gives $D\ne\varnothing$ and
$\sup_{X\in D_N}\dist(X,D)\to0$. Conversely,
$\sup_{X\in D}d_N(X)\le\|d_N-d\|_\infty\to0$.
The same argument applies to $\cP_N(E_N)$ for varying nonempty
compact sets $E_N\subset Q$.

From now on $N$ runs through the subsequence in \eqref{eq:family}.
Each $X\in\cP$ is the uniform limit of paths $P_{N,z_N}$ with
$z_N\in Q$, and every subsequential limit of such paths belongs
to $\cP$. Write $X=(x_X,y_X)$. For $0\le a<2$ let
$X_a(t)=X(a+t)-X(a)$ on $[0,2-a]$. For $i=0,1$ let
\[
 \cP^i=\{X\in\cP:x_X(t)=it\ \text{for all }t\in[0,2]\}.
\]

\pdfbookmark[3]{Lemma 3.2. Properties of the limit paths}{proof.paths}
\begin{lem}\label{lem:paths}
The family $\cP$ has the following properties.
\begin{enumerate}
\item[\rm (i)] Every $X\in\cP$ satisfies $X(0)=0$. There is an
$X_*\in\cP$ such that
\begin{equation}\label{eq:exc}
                            |y_{X_*}(1)|=1 .
\end{equation}
\item[\rm (ii)] For every $0\le a<2$, as subsets of $C([0,2-a],\R^2)$,
\begin{equation}\label{eq:shift}
      \{X_a:X\in\cP\}=\{X|_{[0,2-a]}:X\in\cP\}.
\end{equation}
\item[\rm (iii)] For every $X\in\cP$,
\begin{equation}\label{eq:speed}
       0\le x_X(t)-x_X(s)\le t-s\qquad\forall\,0\le s<t\le2 .
\end{equation}
\item[\rm (iv)] Both $\cP^0$ and $\cP^1$ are nonempty. For $i=0,1$,
\begin{equation}\label{eq:average}
 0\in\conv\{y_Z(t)-y_Z(s):Z\in\cP^i\}
                      \qquad\forall\,0\le s<t\le2 .
\end{equation}
\end{enumerate}
\end{lem}

\begin{proof}
(i) All paths start at zero. Choose $z_N$ with $|\psi_N(z_N)|=H_N$.
Any limit of a subsequence of $P_{N,z_N}$ satisfies \eqref{eq:exc}.

(ii) Let $j=\lfloor Na\rfloor$ and $a_N=j/N$. For $0\le t\le2-a$,
\[
 P_{N,z}(a_N+t)-P_{N,z}(a_N)=P_{N,F^jz}(t).
\]
As $f^j$ is onto, the right side runs through all restrictions of
$\cP_N$ to $[0,2-a]$. Replacing $a_N$ by $a$ changes the left side
by at most $2\omega_2(1/N)$. The maps $X\mapsto X_a$ and
$X\mapsto X|_{[0,2-a]}$ have Lipschitz constants $2$ and $1$.
Thus the Hausdorff distance between the two compact sets in
\eqref{eq:shift} is at most
$3d_H(\cP_N,\cP)+2\omega_2(1/N)\to0$.

(iii) Fix $0<h\le2$ and let $k=\lfloor Nh\rfloor$. The first
coordinate of $P_{N,z}(h)$ differs from $\phi_k(z)/(\ell N)$ by at
most $\omega_2(1/N)$. By \eqref{eq:extremes},
\[
 \frac{\min_Q\phi_k}{\ell N}\longrightarrow0,\qquad
 \frac{\max_Q\phi_k}{\ell N}\longrightarrow h ,
\]
since $k/N\to h$. Hence $0\le x_X(h)\le h$. Apply (ii) with $a=s$
and $h=t-s$ to obtain \eqref{eq:speed}.

(iv) For each endpoint measure $\mu_i$ of Lemma~\ref{lem:fixed},
let $\lambda_{i,N}$ be its image under $z\mapsto P_{N,z}$, which
is well defined on $\T^2$ by periodicity. A subsequence converges
weakly on $\mathcal K$ to a probability measure $\lambda_i$.
It is supported on $\cP$, since
\[
 \int\dist(X,\cP)\,d\lambda_{i,N}(X)\le d_H(\cP_N,\cP)\longrightarrow0 .
\]
For $t\in[0,2]$, let $k=\lfloor Nt\rfloor$. At the time $k/N$,
\[
 \int X(k/N)\,d\lambda_{i,N}(X)
      =S_N\int V_k\,d\mu_i=(ik/N,0).
\]
Replacing $k/N$ by $t$ on the left changes the integral by at most
$\omega_2(1/N)$. Evaluation at $t$ is continuous, so
\[
                     \int X(t)\,d\lambda_i(X)=(it,0).
\]
Since $0\le x_X(2)\le2$, the equality at $t=2$ implies $x_X(2)=2i$
almost everywhere for $\lambda_i$. By (iii), both $x_X(t)$ and
$t-x_X(t)$ are nondecreasing and vanish at zero. One of them vanishes
also at $2$, hence on $[0,2]$. Thus $\lambda_i(\cP^i)=1$.
Now \eqref{eq:average} follows by integrating $y_X(t)-y_X(s)$
over the compact family $\cP^i$.
\end{proof}

\begin{remark}
We shall use \eqref{eq:shift} in the following form. For any
$X\in\cP$ there is a $Z\in\cP$ such that $Z(1+t)-Z(1)=X(t)$
for all $0\le t\le1$.
\end{remark}

\subsection{A comparison lemma}\label{sub:comparison}
For $c\in\R$ let $L_c=\{(u,v)\in\R^2:u=c\}$. If a compact set
$K\subset\R^2$ meets $L_c$, let
\[
                I_c(K)=\conv\{v:(c,v)\in K\}.
\]
This is the closed interval between the least and greatest heights
of $K$ on $L_c$. If $K\cap L_c=\varnothing$, let $I_c(K)=\varnothing$.

Suppose all the relative paths in part (i) below start to the
left of $L_c$ and end to its right. If two of them meet $L_c$ in
just one point each, the two points coincide, even if the crossing
times differ.

\begin{lem}\label{lem:comparison}
Let $c\in\R$. For $i=0,1$ define $A_i$ and $B_i$ as follows.

\smallskip\noindent
{\rm (i)} Let $E_N\subset Q$ be closed line segments such that
$d_H(\cP_N(E_N),\cC)\to0$ for some nonempty compact $\cC\subseteq\cP$.
Choose $X^{0},X^{1}\in\cC$, $Z\in\cP$ and $0\le a<b\le2$.
With $t_0=a$ and $t_1=b$, let
\[
 A_i=\{X^{i}(t)-Z(t):a\le t\le b\},\qquad
 B_i=\{Y(t_i)-Z(t_i):Y\in\cC\}.
\]
Thus $A_i$ is the image of one relative path and $B_i$ consists
of all relative positions at time $t_i$.

\smallskip\noindent
{\rm (ii)} Let $X\in\cP$ and $0\le s_0<s_1<t_0<t_1\le2$.
On $R=[s_0,s_1]\times[t_0,t_1]$ consider the average velocity
$U_X(s,t)=(X(t)-X(s))/(t-s)$. Let
\[
 A_i=\{U_X(s_i,t):t_0\le t\le t_1\},\qquad
 B_i=\{U_X(s,t_i):s_0\le s\le s_1\}.
\]
In both cases we have
\begin{equation}\label{eq:interval}
 \begin{aligned}
 B_0\subset\{u<c\},\quad B_1\subset\{u>c\}
 &\ \Longrightarrow\ I_c(A_0)\cap I_c(A_1)\ne\varnothing,\\
 A_0\subset\{u<c\},\quad A_1\subset\{u>c\}
 &\ \Longrightarrow\ I_c(B_0)\cap I_c(B_1)\ne\varnothing .
 \end{aligned}
\end{equation}
Both implications also hold with $<$ and $>$ interchanged.
\end{lem}

\begin{proof}
In (i), the sets $\cP_N(E_N)$ are continuous images of segments.
Their Hausdorff limit $\cC$ is therefore connected, as is $B_i$
by continuity of evaluation at $t_i$. The other sets are continuous
images of intervals.
Moreover, $A_i\cap B_j$ contains $X^i(t_j)-Z(t_j)$ in (i) and
$U_X(s_i,t_j)$ in (ii).
Thus if $L_c$ strictly separates one pair, both sets of the other pair meet $L_c$.

Suppose $B_0\subset\{u<c\}$ and $B_1\subset\{u>c\}$, but the height
intervals of $A_0,A_1$ are disjoint. Consider first the case in which
$I_c(A_0)$ lies below $I_c(A_1)$. Choose $p=(c,d)$ with
\[
                   \max I_c(A_0)<d<\min I_c(A_1).
\]
The compact sets $B_0,B_1,A_0,A_1$ are disjoint, respectively,
from the closed sets
\[
 \begin{aligned}
 K_0&=\{u\ge c\}, & K_1&=\{u\le c\},\\
 K_2&=\{u=c,\ v\ge d\}, & K_3&=\{u=c,\ v\le d\}.
 \end{aligned}
\]
In particular, all four distances are positive. Let
\[
 2\delta=\min\bigl\{\dist(B_0,K_0),\dist(B_1,K_1),
                     \dist(A_0,K_2),\dist(A_1,K_3)\bigr\}.
\]
For any of these four pairs $(E,K)$ and any $w$ with
$\dist(w,E)<\delta$, we have $p\in K$ and
\[
 |w-p|\ge\dist(w,K)\ge\dist(E,K)-\dist(w,E)>\delta .
\]
Thus every point within distance $\delta$ of $E$ lies outside $K$.

Consider the rectangle $R$ in (ii). Write $U_X(s,t)=(u,v)$.
Since $U_X(s,t_i)\in B_i$ and $U_X(s_i,t)\in A_i$, we have
\[
 \begin{array}{lll}
 u<c &\text{on }t=t_0, & u>c\quad\text{on }t=t_1,\\
 v<d &\text{if }s=s_0,\ u=c, & v>d\quad\text{if }s=s_1,\ u=c .
 \end{array}
\]
Let $(\bar s,\bar t)$ be the centre of $R$. On $\partial R$ consider
the two successive homotopies
\[
 \begin{aligned}
 H^1_\lambda&=\bigl(u,(1-\lambda)v+\lambda(d+s-\bar s)\bigr),\\
 H^2_\lambda&=\bigl((1-\lambda)u+\lambda(c+t-\bar t),d+s-\bar s\bigr),
 \end{aligned}
 \qquad 0\le\lambda\le1 .
\]
Here $H^1_0=U_X$ and $H^1_1=H^2_0$. At any boundary point with
$u=c$ we have $s=s_i$ and $(v-d)(s-\bar s)>0$, so $H^1_\lambda$
avoids $p$. Similarly, $s=\bar s$ implies $t=t_i$ and
$(u-c)(t-\bar t)>0$, so $H^2_\lambda$ avoids $p$. The final curve
$(c+t-\bar t,d+s-\bar s)$ goes once around a rectangle centred
at $p$. Hence $|\ind(U_X|_{\partial R},p)|=1$.

For the second implication in \eqref{eq:interval} interchange
$s-\bar s$ and $t-\bar t$ in these formulas. Reversing the order
of either pair changes only the sign of the corresponding term.
Only the inequalities on the four sides enter this argument.

\pdfbookmark[3]{Lemma 3.3 (i). Relative paths}{proof.relative}
\smallskip\noindent
{\rm (i)} We join the initial points in $E_N$ before passing to the
limit, since connectedness alone need not give a path from $X^0$
to $X^1$ in $\cC$. By Hausdorff convergence choose $z_N^i\in E_N$
and $w_N\in Q$ with $P_{N,z_N^i}\to X^i$ and $P_{N,w_N}\to Z$
uniformly. Let $z_N(s)=(1-s)z_N^0+sz_N^1$. On
$R_0=[0,1]\times[a,b]$ define
\[
 \begin{aligned}
 D_N(s,t)&=S_N\bigl(F_{Nt}z_N(s)-F_{Nt}w_N\bigr)\\
 &=P_{N,z_N(s)}(t)-P_{N,w_N}(t)+S_N(z_N(s)-w_N).
 \end{aligned}
\]
The last term has norm at most $\sqrt2\|S_N\|\to0$.
Consequently $D_N(i,\cdot)\to X^i-Z$ uniformly on $[a,b]$.
On the other two sides, $z_N(s)\in E_N$ gives
\[
 \sup_{0\le s\le1}\dist(D_N(s,t_i),B_i)
 \le d_H(\cP_N(E_N),\cC)+\|P_{N,w_N}-Z\|_\infty
      +\sqrt2\|S_N\|\to0 .
\]
For large $N$ the images of $s=i$ and $t=t_i$ lie in the
$\delta$-neighbourhoods of $A_i$ and $B_i$, respectively.
Thus $\dist(p,D_N(\partial R_0))\ge\delta$ and the four inequalities
hold for $D_N$. The same homotopies with $\bar s=1/2$ and
$\bar t=(a+b)/2$ give $|\ind(D_N|_{\partial R_0},p)|=1$.

To use integer equivariance we need a point of $S_N\Z^2$ near $p$.
Choose $k_N\in\Z^2$ nearest to $S_N^{-1}p=\ell Nc\,e+H_Nd\,\nu$
and let $p_N=S_Nk_N$. Then
\[
 |p_N-p|\le\|S_N\|\,|k_N-S_N^{-1}p|\le\|S_N\|/\sqrt2\to0 .
\]
Once $|p_N-p|<\delta$, the segment $[p,p_N]$ is disjoint from
$D_N(\partial R_0)$, so the winding number about $p_N$ is nonzero. Hence
$D_N(s_*,t_*)=p_N$ at some interior point. Otherwise contracting
$R_0$ to its centre would give winding number zero. But integer
equivariance and injectivity of $F_{Nt}$ give, for every $t\in[a,b]$,
\[
 D_N(s_*,t)=p_N
 \iff F_{Nt}z_N(s_*)=F_{Nt}(w_N+k_N)
 \iff z_N(s_*)=w_N+k_N .
\]
Taking $t=t_*$ gives $z_N(s_*)=w_N+k_N$. Hence $D_N(s_*,a)=p_N$,
contrary to $p_N\notin D_N(\partial R_0)$.

\pdfbookmark[3]{Lemma 3.3 (ii). Average velocities}{proof.secant}
\smallskip\noindent
{\rm (ii)} To place $s_0,s_1,t_0,t_1$ on a common time grid, we first
make them rational. The map $U_X$ is uniformly continuous on
\[
       \{(s,t)\in[0,2]^2:t-s\ge(t_0-s_1)/2\}.
\]
We can therefore choose rational endpoints in $[0,2]$ so close to the
original ones that their order is unchanged and each side image moves
by less than $\delta$ in Hausdorff distance. The four inequalities
still hold with the same $p$, so the absolute winding number is
again one. Fix the new rectangle $R$ and a common denominator $M$
of its endpoints.

To compare the average velocity with $p=(c,d)$, let
\[
 W(t)=X(t)-tp=(x_X(t)-ct,y_X(t)-dt),\qquad
 \Delta_W(s,t)=W(t)-W(s).
\]
Since $\Delta_W(s,t)=(t-s)(U_X(s,t)-p)$ and $t-s>0$ on $R$, we have
\[
 \frac{\Delta_W(s,t)}{|\Delta_W(s,t)|}
   =\frac{U_X(s,t)-p}{|U_X(s,t)-p|}
                   \qquad\forall\,(s,t)\in\partial R .
\]
In particular,
\[
 |\ind(\Delta_W|_{\partial R},0)|=1,\qquad
 \mu:=\min_{\partial R}|\Delta_W|>0 .
\]
If $W$ were injective, $\Delta_W$ would avoid zero on all of $R$.
We shall deform $W$ to a simple arc while keeping the difference
nonzero on $\partial R$.

Choose $P_{N,z_N}\to X$ uniformly along the subsequence in
\eqref{eq:family}. For all large $N$ let
\[
 m=m_N=M\lfloor\sqrt{H_N}\rfloor,\qquad
 q=q_N=\lfloor N/m\rfloor .
\]
The four endpoints belong to $m^{-1}\Z$. A time step $1/m$
corresponds to approximately $q$ iterates of $F$, with
\[
             0\le\frac jm-\frac{jq}{N}\le\frac{2m}{N}
                       \qquad\forall\,0\le j\le2m .
\]
We also need the total rounding error over $2m$ steps to tend to zero. Since $H_N\to\infty$ and $H_N=o(N)$,
we have $m\to\infty$, $m/N\to0$ and, for all large $N$,
\[
 m\|S_N\|=m\max\left\{\frac1{\ell N},\frac1{H_N}\right\}
          =\frac m{H_N}\le\frac M{\sqrt{H_N}}\longrightarrow0 .
\]

To approximate $W(j/m)$ by an orbit, we must subtract $p/m$
at each step in the rescaled plane. In the original coordinates
the corresponding translation is determined by \eqref{eq:rescale},
\[
 P_{N,z_N}(jq/N)-\frac jm p
 =S_N\bigl(F^{jq}z_N-z_N-jv_N\bigr),\qquad
 v_N=qr+\frac{S_N^{-1}p}{m}.
\]
We approximate $v_N$ by an integer vector $k_N$ so that
$(F^q-k_N)^j=F^{jq}-jk_N$ by integer equivariance. Choose a unit
lattice square containing $v_N$. Its vertices cannot all lie on
$qr+\R e$. Choose a vertex $k_N$ off this line.
Since $\rho(F)\subset r+\R e$ and $|k_N-v_N|\le\sqrt2$, we have
\[
 k_N/q\notin\rho(F),\qquad
 \e_N:=S_N(k_N-v_N),\qquad |\e_N|\le\sqrt2\|S_N\|.
\]
Let $A_Nz=S_N(z-z_N)$, so $A_Nz_N=0$, and define
\[
                   G=G_N=A_N\circ(F^q-k_N)\circ A_N^{-1}.
\]
The plane homeomorphism $G$ preserves orientation and has no fixed
point. Indeed, a fixed point would give $F^qz=z+k_N$ and hence
$F^{jq}z=z+jk_N$ for all $j\ge1$. This would give
$k_N/q\in\rho(F)$, a contradiction.

Write $x_j=G^j(0)$ for $j\in\Z$. The quantities $m,q,G,x_j$ and
the arcs $\sigma_j$ and homotopies $h_j$ below depend on $N$.
The data $R,p,M,W,\mu$ are fixed.
Since $x_j=A_N(F^{jq}z_N-jk_N)$, we obtain for $0\le j\le2m$
\[
 \begin{aligned}
 x_j-W(j/m)&=P_{N,z_N}(jq/N)-X(j/m)-j\e_N,\\
 G(A_Nz)-A_Nz&=P_{N,z}(q/N)-p/m-\e_N .
 \end{aligned}
\]
Using $q/N\le1/m$, periodicity in $z$ and the common modulus of
continuity $\omega_2$ from Section~\ref{sec:compact}, we obtain
\[
 \begin{aligned}
 \delta_N:=\max_{0\le j\le2m}|x_j-W(j/m)|
   &\le\|P_{N,z_N}-X\|_\infty+\omega_2(2m/N)+2m|\e_N|\to0,\\
 \eta_N:=\|G-\id\|_\infty
   &\le\omega_2(1/m)+|p|/m+|\e_N|\to0 .
 \end{aligned}
\]

We join $x_j$ to $x_{j+1}$ in two ways. Short arcs give a uniform
approximation to $W$. The iterates of a single translation arc
will give a simple arc.

Recall that a translation arc at $x$ is a simple arc $\sigma$
from $x$ to $Gx$ with $\sigma\cap G\sigma=\{Gx\}$. To choose
one near $x$, let $D=\overline B(x,r_x)$, where
\[
 r_x=\min_{v\in\R^2}\max\{|v-x|,|Gv-x|\}
                  \le |Gx-x|\le\eta_N .
\]
The minimum is attained since $|v-x|\to\infty$ as $|v|\to\infty$.
It is positive since $Gx\ne x$. By minimality $D$ and $GD$ meet
but have disjoint interiors. For $w\in D\cap GD$ the two points
$w,G^{-1}w$ are distinct and lie on $\partial D$. The critical
disk construction in \cite[Section~1.c, pp.~7--8]{LR} gives the
translation arc
\[
 \sigma=[x,w]\cup G[x,G^{-1}w]\subset D\cup GD
                                  \subset\overline B(x,2\eta_N).
\]
The last inclusion follows from $r_x\le\eta_N$ and $|Gv-v|\le\eta_N$.

For $0\le j<2m$ choose such an arc $\sigma_j$ at $x_j$, parametrized
injectively on $[0,1]$ from $x_j$ to $x_{j+1}$. A small disk about
$0$ is disjoint from its image under $G$, hence from every nontrivial
iterate by the free disk lemma \cite[Lemma~1.1]{LR}. Thus the points
$x_j$ are distinct. Applying $G^j$ to
$\sigma_0\cap G\sigma_0=\{x_1\}$ shows that $G^j\sigma_0$ is
another translation arc with the same endpoints. Since
$\mathcal O(x_j)=\mathcal O(0)=\{G^k(0):k\in\Z\}$, Le Roux
\cite[Proposition~1.4]{LR} gives a homotopy $h_j$ with
\[
 \begin{aligned}
 h_j(0,\theta)&=\sigma_j(\theta),&
 h_j(1,\theta)&=G^j(\sigma_0(\theta)),\\
 h_j(\lambda,0)&=x_j,& h_j(\lambda,1)&=x_{j+1}
 \end{aligned}
\]
such that $h_j(\lambda,[0,1])\cap\mathcal O(0)=\{x_j,x_{j+1}\}$
for every $\lambda\in[0,1]$.

Concatenate these homotopies to obtain paths
$\Gamma_{N,\lambda}:[0,2]\to\R^2$ by setting
\[
 \Gamma_{N,\lambda}\left(\frac{j+\theta}{m}\right)
      =h_j(\lambda,\theta),\qquad 0\le\theta,\lambda\le1 .
\]
Adjacent pieces agree at the nodes, where
$\Gamma_{N,\lambda}(j/m)=x_j$. For $j/m\le t\le(j+1)/m$,
$\Gamma_{N,0}(t)$ lies in $\sigma_j\subset\overline B(x_j,2\eta_N)$.
Thus, with $\omega_W$ the modulus of continuity of $W$,
\[
 \begin{aligned}
 |\Gamma_{N,0}(t)-W(t)|
 &\le |\Gamma_{N,0}(t)-x_j|+|x_j-W(j/m)|+|W(j/m)-W(t)|\\
 &\le 2\eta_N+\delta_N+\omega_W(1/m).
 \end{aligned}
\]
The bound is independent of $t$, so
\[
 \|\Gamma_{N,0}-W\|_\infty\longrightarrow0
                       \qquad\text{as }N\to\infty .
\]

Fix $N$ so large that $2\|\Gamma_{N,0}-W\|_\infty<\mu$ and let
\[
      \Delta_{N,\lambda}(s,t)=\Gamma_{N,\lambda}(t)-\Gamma_{N,\lambda}(s).
\]
First, the straight-line homotopy from $W$ to $\Gamma_{N,0}$ induces
the homotopy $(1-\lambda)\Delta_W+\lambda\Delta_{N,0}$ of differences.
On $\partial R$ we have
\[
 \big|(1-\lambda)\Delta_W+\lambda\Delta_{N,0}\big|
 \ge\mu-|\Delta_{N,0}-\Delta_W|
 \ge\mu-2\|\Gamma_{N,0}-W\|_\infty>0 .
\]
Hence $|\ind(\Delta_{N,0}|_{\partial R},0)|=1$.

Next we deform $\Gamma_{N,0}$ to $\Gamma_{N,1}$ by the homotopies $h_j$.
On each side of $R$ one time is a grid point. On a horizontal
side, $t=k/m$ and $s\in[j/m,(j+1)/m]\subset[s_0,s_1]$, so
\[
                \frac{j+1}{m}\le s_1<t_0\le\frac{k}{m}.
\]
Thus $k>j+1$. The point $\Gamma_{N,\lambda}(t)=x_k$ is fixed, while
$\Gamma_{N,\lambda}(s)=h_j(\lambda,ms-j)$ avoids $x_k$
(Figure~\ref{fig:grid}). On a vertical side $s=k/m$ and
$t\in[j/m,(j+1)/m]\subset[t_0,t_1]$. Now
$k/m\le s_1<t_0\le j/m$, so $k<j$ and again the two points
are distinct. Hence $\Delta_{N,\lambda}$ avoids zero on $\partial R$
for all $\lambda\in[0,1]$.

\begin{figure}[htbp]
\centering
\includegraphics[width=0.96\linewidth]{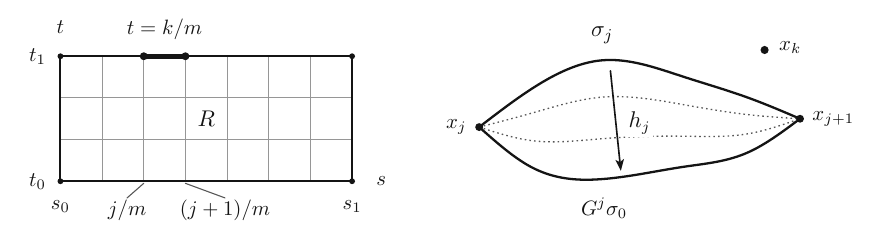}
\caption{On the thick segment $t=k/m$. The homotopy $h_j$ fixes $x_j$ and
$x_{j+1}$ and avoids $x_k$.}
\label{fig:grid}
\end{figure}

Finally, $\Gamma_{N,1}$ consists of the successive iterates
$G^j\sigma_0$. Consecutive arcs meet only at their common endpoint,
and nonconsecutive arcs are disjoint by Brouwer's translation arc
theorem~\cite[Corollary~1.2]{LR}. Thus $\Gamma_{N,1}$ is injective.
As $s<t$ on $R$, $\Delta_{N,1}$ avoids zero on all of $R$. Contracting
$R$ to its centre now gives
\[
 1=|\ind(\Delta_{N,0}|_{\partial R},0)|
  =|\ind(\Delta_{N,1}|_{\partial R},0)|=0 ,
\]
a contradiction.
\end{proof}

\subsection{Two consequences of the comparison lemma}\label{sub:graphs}
By \eqref{eq:speed}, both $x_X(t)$ and $t-x_X(t)$ are nondecreasing.
We first consider an interval on which one of them is constant.

\pdfbookmark[3]{Lemma 3.4. Constant intervals}{proof.flat}
\begin{lem}\label{lem:flat}
Let $X=(x,y)\in\cP$ and let $u(t)=x(t)$ or $u(t)=t-x(t)$.
If $0\le a<b<T\le2$ and
\[
 u(a)=u(b)<u(t)\qquad\forall\,t\in(b,T],
\]
then there are $\alpha,m\in\R$ such that
\begin{equation}\label{eq:plane}
 y(t)=y(a)+\alpha(t-a)+m\bigl(u(t)-u(a)\bigr)
                  \qquad\forall\,t\in[a,T].
\end{equation}
\end{lem}

\begin{proof}
For $s<t$, set
\[
 U(s,t)=\frac{u(t)-u(s)}{t-s},\qquad
 V(s,t)=\frac{y(t)-y(s)}{t-s}.
\]
If $u(t)=x(t)$, then $U_X=(U,V)$. If $u(t)=t-x(t)$, then
$U_X=(1-U,V)$. In the second case, $U=c$ corresponds to
$L_{1-c}$ for $U_X$. The two sides get interchanged, but the
heights do not change. Hence \eqref{eq:interval} applies to
$(U,V)$ in either case.

We first show that $V(s,b)$ does not depend on $s\in[a,b)$.
Suppose otherwise. Then there are $a\le s_0<s_1<b$ with
$V(s_0,b)\ne V(s_1,b)$. By continuity, we can choose
$b'\in(b,T]$ so that the intervals
$V(s_0,[b,b'])$ and $V(s_1,[b,b'])$ are disjoint. Since $u$ is
constant on $[a,b]$,
\[
 U(s,b)=0,\qquad
 U(s,b')=\frac{u(b')-u(b)}{b'-s}
 \ge\frac{u(b')-u(b)}{b'-a}>0
                     \qquad\forall\,s\in[s_0,s_1].
\]
Pick $c$ with
\[
 0<c<\frac{u(b')-u(b)}{b'-a}.
\]
On the rectangle $[s_0,s_1]\times[b,b']$, the edge $t=b$ has
$U=0<c$, while the edge $t=b'$ has $U>c$. Thus these two edges
lie on opposite sides of $U=c$. But the height intervals on
$s=s_0$ and $s=s_1$ are disjoint. This contradicts
\eqref{eq:interval}.

Let $\alpha$ be the common value of $V(s,b)$. Then
$y(t)=y(a)+\alpha(t-a)$ for $t\in[a,b]$. Define
\[
 \tilde u(t)=u(t)-u(a),\qquad
 \tilde y(t)=y(t)-y(a)-\alpha(t-a).
\]
Both functions vanish on $[a,b]$. Hence
\[
 V(s,t)=\alpha+U(s,t)\frac{\tilde y(t)}{\tilde u(t)},
                 \qquad\forall\,a\le s\le b<t\le T .
\]
Fix any $t_*\in(b,T]$ and choose $c$ such that
\[
 U(a,t_*)=\frac{\tilde u(t_*)}{t_*-a}<c<
          \frac{\tilde u(t_*)}{t_*-b}=U(b,t_*).
\]
By continuity, $U(a,t)<c<U(b,t)$ on some interval around $t_*$
inside $(b,T]$. Take $t_0<t_1$ in this interval. Apply the second
implication in \eqref{eq:interval} on $[a,b]\times[t_0,t_1]$. For
$t=t_i$, the only height at $U=c$ is
$\alpha+c\tilde y(t_i)/\tilde u(t_i)$. These two heights agree.
Since $c>0$, the ratio $\tilde y/\tilde u$ is locally constant on
$(b,T]$, and therefore constant there. Denote its value by $m$.
This gives \eqref{eq:plane}.
\end{proof}

\pdfbookmark[3]{Lemma 3.5. Equality of paths}{proof.graph}
\begin{lem}\label{lem:graph}
Let $\cC$ be as in Lemma~\ref{lem:comparison}(i) and let
$J\subseteq(0,2)$ be an open interval. Suppose there are a continuous
function $g:[0,2]\to\R$ and a constant $A$ such that
\[
 y_Y(t)=g(x_Y(t))+At\qquad\forall\,Y\in\cC,\quad t\in J .
\]
Then all paths in $\cC$ coincide on $J$.
\end{lem}

\begin{proof}
Suppose that $X(a)\ne Y(a)$ for some $X,Y\in\cC$ and $a\in J$.
Since the second coordinate at time $a$ is determined by the
first, we may assume that $x_X(a)<x_Y(a)$. Choose $c$ strictly
between these two numbers and $h_0>0$ sufficiently small so that
\[
 x_X(a)+h_0<c<x_Y(a)-h_0,\qquad [a,a+h_0]\subset J.
\]

Let $0<h<h_0$ and $Z\in\cP$. Write
$(u,v)=Z(a+h)-Z(a)$ and $c_Z=c-x_Z(a)$.
By \eqref{eq:speed}, for every $t\in[a,a+h]$,
\[
 x_X(t)\le x_X(a)+h<c
 \le c_Z+x_Z(t)\le c+h<x_Y(a)\le x_Y(t).
\]
Thus the relative paths $X-Z$ and $Y-Z$ lie on opposite sides
of $L_{c_Z}$ throughout $[a,a+h]$.

For $W\in\cC$, the condition $W(t)-Z(t)\in L_{c_Z}$ amounts to
\[
 x_W(t)=c_Z+x_Z(t)
 =\begin{cases}
    c,   & t=a,\\
    c+u, & t=a+h.
  \end{cases}
\]
By the hypothesis on $\cC$, the corresponding heights are
$g(c)+Aa-y_Z(a)$ and $g(c+u)+A(a+h)-y_Z(a+h)$, respectively.
Lemma~\ref{lem:comparison}(i) shows that both heights occur
and are equal. Consequently,
\begin{equation}\label{eq:graph}
                  v=g(c+u)-g(c)+Ah .
\end{equation}

For $i=0,1$, every $Z\in\cP^i$ has $u=ih$. Hence
\eqref{eq:graph} gives the same vertical increment for all
$Z\in\cP^i$. By \eqref{eq:average}, this increment must be zero.
It follows that
\[
 Ah=0,\qquad g(c+h)-g(c)+Ah=0
                  \qquad\forall\,0<h<h_0.
\]
Thus $A=0$ and $g$ is constant on $[c,c+h_0)$.
Since $0\le u\le h$, another application of \eqref{eq:graph}
gives
\[
 y_Z(a+h)-y_Z(a)=0
       \qquad\forall\,Z\in\cP,\quad 0<h<h_0.
\]

By \eqref{eq:shift}, the set of vertical increments over an
interval of length $h$ is independent of its initial time.
Therefore,
\[
 y_Z(b+h)=y_Z(b)
 \qquad\forall\,Z\in\cP,\quad 0\le b\le2-h,\quad 0<h<h_0.
\]
Choose $n\in\mathbb N$ with $1/n<h_0$. Since $Z(0)=0$,
\[
 y_Z(1)=\sum_{j=0}^{n-1}
 \left[
 y_Z\left(\frac{j+1}{n}\right)
 -y_Z\left(\frac{j}{n}\right)
 \right]=0
 \qquad\forall\,Z\in\cP,
\]
contrary to \eqref{eq:exc}.
\end{proof}

\subsection{Proof of Proposition~\ref{prop:slow}}\label{sub:proofslow}
\pushQED{\qed}
Assume \eqref{eq:contr}. Lemma~\ref{lem:paths}(iv) gives
$X\in\cP^1$ and $S\in\cP^0$. Write $X(t)=(t,f_1(t))$.
We first build a family $\cC$ containing $X$ such that every path in
$\cC$ has reached $x=1$ by time $2$. For the comparison on $[1,2]$ we
shall later pass to a subfamily $\cD$ satisfying $x_Y(2)\le3/2$ for
every $Y\in\cD$.

\begin{figure}[htbp]
\centering
\includegraphics[width=0.97\linewidth]{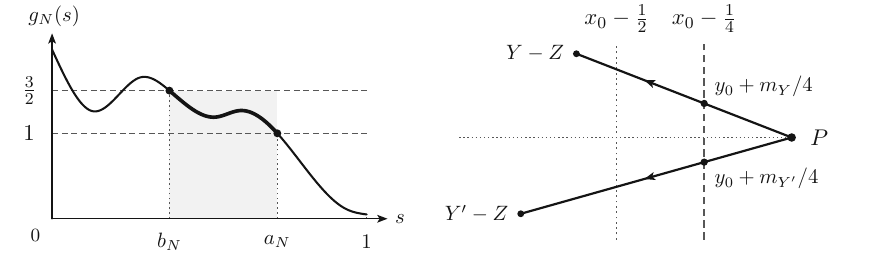}
\caption{The interval $[b_N,a_N]$ used to select $\cD$.
Lemma~\ref{lem:comparison}(i) rules out the two distinct heights
at $x=x_0-1/4$ on the right.}
\label{fig:select}
\end{figure}

By \eqref{eq:family}, there are $z_N^+,z_N^-\in Q$ with
$P_{N,z_N^+}\to X$ and $P_{N,z_N^-}\to S$ uniformly. Set
\[
 z_N(s)=(1-s)z_N^++sz_N^-,\qquad
 g_N(s)=\pr_1 P_{N,z_N(s)}(2),\qquad 0\le s\le1.
\]
Since $g_N(0)\to2$ and $g_N(1)\to0$, we may take $N$ large enough
that $g_N(0)>3/2$ and $g_N(1)<1$. Define
\[
 a_N=\min\{s\in[0,1]:g_N(s)=1\},\qquad
 b_N=\max\{s\in[0,a_N]:g_N(s)=3/2\}.
\]
Continuity gives $0<b_N<a_N<1$, and $g_N\ge1$ on $[0,a_N]$.
If $g_N$ were larger than $3/2$ somewhere on $[b_N,a_N]$, then,
before reaching $g_N(a_N)=1$, it would have to take the value
$3/2$ again at a point to the right of $b_N$. This contradicts the
definition of $b_N$. Hence
$g_N([b_N,a_N])=[1,3/2]$ (see Figure~\ref{fig:select}).

Passing to a common subsequence, using the compactness argument from
Section~\ref{sec:compact}, we may arrange that in Hausdorff distance
\[
 \cP_N(z_N([0,a_N]))\longrightarrow\cC,\qquad
 \cP_N(z_N([b_N,a_N]))\longrightarrow\cD .
\]
Both families satisfy the hypothesis of Lemma~\ref{lem:comparison}(i).
Because $z_N(0)=z_N^+$ and $[b_N,a_N]\subset[0,a_N]$, we have
$X\in\cC$ and $\cD\subseteq\cC$. The map $Y\mapsto x_Y(2)$ is
$1$-Lipschitz. Therefore
\begin{equation}\label{eq:terminal}
 x_Y(2)\ge1,\quad\forall\,Y\in\cC,\quad\text{and}\quad
 \{x_Y(2):Y\in\cD\}=[1,3/2].
\end{equation}

Fix $Y=(x,y)\in\cC$. First suppose that $x^{-1}(c)=\{t\}$ for some
$0<c<1$. Take any $Z=(0,z)\in\cP^0$. Every relative path $W-Z$ with
$W\in\cC$ starts on the line $x=0$ and ends in $x\ge1$. The path
$X-Z$ meets $x=c$ only at time $c$, while $Y-Z$ meets $x=c$ only at
time $t$. Lemma~\ref{lem:comparison}(i) gives
\[
       f_1(c)-z(c)=y(t)-z(t)\qquad\forall\,Z\in\cP^0.
\]
Equation \eqref{eq:speed} gives $t\ge c$. If $t>c$, the identity above
shows that every increment $z(t)-z(c)$ equals the same number
$y(t)-f_1(c)$. By \eqref{eq:average}, zero belongs to the convex hull
of these increments. Hence this common value is zero, and
$y(t)=f_1(c)$. The case $t=c$ gives the same conclusion directly.

It remains to consider the case where $x^{-1}(c)=[a,b]$ with
$a<b$ and $0\le c<1$. Since $x$ is nondecreasing and
$x(2)\ge1$ by \eqref{eq:terminal}, we have $b<2$.

There are at most countably many values of $c$ for which
$x^{-1}(c)$ is a nondegenerate interval, since the interiors
of these intervals are pairwise disjoint. Thus, for arbitrarily
small $h>0$, we have $c+h<1$ and $x^{-1}(c+h)=\{t_h\}$.
By the preceding argument,
\[
             t_h>b,\qquad y(t_h)=f_1(c+h).
\]
As $h\to0^+$ through these values, $t_h\to b$. Indeed, any
limit point of $t_h$ belongs to $x^{-1}(c)$ by continuity
and is at least $b$. It follows that
\[
             y(b)=\lim_{h\to0^+}f_1(c+h)=f_1(c).
\]
For $c>0$, the same argument with $c-h$ in place of $c+h$
gives $y(a)=f_1(c)$. For $c=0$, this follows from
$a=0$ and $y(0)=f_1(0)=0$.

Since $x(t)=c$ on $[a,b]$ and $x(t)>c$ for $b<t\le2$,
Lemma~\ref{lem:flat} with $u=x$ and $T=2$ implies that
$y$ is affine on $[a,b]$. As $y(a)=y(b)$, we obtain
\[
             y(t)=f_1(c)\qquad\forall\,t\in[a,b].
\]
Consequently, every $Y=(x,y)\in\cC$ satisfies
\[
             y(t)=f_1(x(t))\qquad\text{whenever }x(t)<1.
\]

By \eqref{eq:speed}, $x(t)\le t$, so the above identity
holds throughout $(0,1)$. Lemma~\ref{lem:graph}, applied
with $g=f_1$, $A=0$ and $J=(0,1)$, shows that all paths
in $\cC$ coincide on $(0,1)$. Since $X\in\cC$, continuity
gives
\begin{equation}\label{eq:agree}
       Y|_{[0,1]}=X|_{[0,1]}\qquad\forall\,Y\in\cC .
\end{equation}

Fix $Y\in\cD$. Put $u_Y(t)=t-x_Y(t)$. This function is nondecreasing
and vanishes on $[0,1]$. By \eqref{eq:terminal}, it also satisfies
$u_Y(2)\ge1/2$. Hence
\[
 b_Y=\max u_Y^{-1}(0)\in[1,2).
\]
Apply Lemma~\ref{lem:flat} with $u=u_Y$, $a=0$, $b=b_Y$ and $T=2$.
This gives
\[
 y_Y(t)=\alpha_Yt+m_Yu_Y(t).
\]
Evaluate at $t=1$ and use \eqref{eq:agree}. We obtain
$\alpha_Y=f_1(1)=:\alpha$. Consequently,
\[
 y_Y(t)=\alpha t+m_Yu_Y(t)\quad\forall\,0\le t\le2,\qquad
 X(t)=(t,\alpha t)\quad\forall\,0\le t\le1 .
\]

It remains to compare the coefficients $m_Y$. Apply
\eqref{eq:shift} with $a=1$. Choose $Z\in\cP$ such that
\[
 Z(t)-Z(1)=X(t-1)=(t-1,\alpha(t-1))
                           \qquad\forall\,1\le t\le2 .
\]
Let $P=(x_0,y_0)=X(1)-Z(1)$. Use this same $Z$ for every $Y\in\cD$.
Then
\[
 Y(t)-Z(t)=\bigl(x_0-u_Y(t),y_0+m_Yu_Y(t)\bigr)
                           \qquad\forall\,1\le t\le2 .
\]
At time $1$, all these relative paths pass through $P$. At time $2$,
their first coordinates are at most $x_0-1/2$. Therefore they cross
the line $x=x_0-1/4$ from right to left
(Figure~\ref{fig:select}). On this line we have $u_Y(t)=1/4$, so the
only possible height is $y_0+m_Y/4$. Lemma~\ref{lem:comparison}(i)
says that this height is the same for any two paths in $\cD$. Hence
$m_Y$ does not depend on $Y$. Denote its common value by $m$.

Substituting $u_Y(t)=t-x_Y(t)$ gives
\[
 y_Y(t)=-m x_Y(t)+(\alpha+m)t
              \qquad\forall\,Y\in\cD,\quad 0\le t\le2 .
\]
Lemma~\ref{lem:graph} with $g(x)=-mx$, $A=\alpha+m$ and $J=(0,2)$
now shows that all paths in $\cD$ coincide on $(0,2)$, hence also
at $2$ by continuity. This contradicts \eqref{eq:terminal}.\popQED

\section{Deviations in a rational direction}\label{sec:cyl}
In this section we estimate the growth of the deviations in a
direction normal to a primitive vector $p\in\Z^2$. The vector $p$
is fixed. We keep $V_i$ as in \eqref{eq:V} and write
\[
 P=|p|,\qquad e'=p/P,\qquad \nu'=(e')^\perp,\qquad
 K_n=\max_{0\le i\le n}\sup_z|\langle V_i(z),\nu'\rangle|.
\]
When $e'=e$ we have $K_n=H_n$. In general, we shall compare the
two quantities in Section~\ref{sec:finish}.
\begin{prop}\label{prop:increase}
Let $c\ge\max\{1,4/\ell\}$ and let $B>2$ be an integer such that
$(B-2)\ell/4>16L+11$. If $\langle e,e'\rangle\ge1/2$ and
$m=\lceil cP\rceil$, then
\begin{equation}\label{eq:gain}
 K_{BN}-K_m-\frac8P
 \ \ge\ \frac43\left(K_N-K_m-\frac8P\right),\qquad N\ge m .
\end{equation}
\end{prop}

We give the proof at the end of Section~\ref{sub:compare}.
Let $T=(B-2)N$. On the annulus $\R^2/\Z p$, we take $p$ as
the unit of horizontal displacement. The invariant measures
corresponding to the endpoints of $\rho(F)$ give two orbits
whose signed horizontal separation increases by at least
$\ell T/(2P)$ from time $0$ to time $T$.

Suppose that the inequality in \eqref{eq:gain} is strictly
reversed. We can then choose lifts of the two initial points
in a common strip. Using two crosscuts of this strip alternately,
we count, with sign, the translates separating the two orbit
points. Over any interval of at most $m$ iterates, this count
changes by at most one. Comparing the count at times $0$ and $T$
with the corresponding horizontal separations gives a
contradiction.

\subsection{Coordinates on the annular cover}\label{sub:pair}
Choose $q\in\Z^2$ with $\det(p,q)=1$. Define the linear map
\[
 S_p z=\bigl(P^{-1}\langle z,e'\rangle,\ P\langle z,\nu'\rangle\bigr).
\]
It sends $p$ to $(1,0)$ and $q$ to $b_*=(\omega,1)$, because
$P\langle q,\nu'\rangle=\det(p,q)$. Hence
\[
 \Lambda_\omega=S_p\Z^2=\Z(1,0)+\Z b_*,\qquad
 \omega=P^{-1}\langle q,e'\rangle,\qquad \tau(x,y)=(x+1,y).
\]
The quotient by $\langle\tau\rangle$ is the cylinder of circumference one.
The square $Q=[0,1]^2$ meets every class modulo $\Lambda_\omega$. To
see this, subtract an integer multiple of $b_*$ so that the height lies
in $[0,1)$, and then apply a horizontal integer translation to put the
first coordinate in $[0,1)$.

Set $\widetilde F=S_pFS_p^{-1}$ and $\widetilde r=S_pr$.
In this section only, $\phi_k,\psi_k$ denote the components in the new
coordinates. For $v=S_pz$,
\begin{equation}\label{eq:G}
 \begin{aligned}
  (\phi_k(v),\psi_k(v))&=S_pV_k(z)=\widetilde F^kv-v-k\widetilde r,\\
  G_k(v)&=\widetilde F^kv-k\widetilde r=(x_k(v),y_k(v)),\\
  x_k(v)&=v_1+\phi_k(v),\qquad y_k(v)=v_2+\psi_k(v).
 \end{aligned}
\end{equation}
Thus $y_k(v)$ is the height at time $k$ in the frame moving with
$\widetilde r$. For each $k\in\Z$, $G_k$ is a homeomorphism, with
$G_k^{-1}(u)=\widetilde F^{-k}(u+k\widetilde r)$. The coordinate change
from time $k$ to time $i$ is $G_iG_k^{-1}$. In general, $G_k$ need not
be the $k$th iterate of $G_1$.

For $\lambda\in\Lambda_\omega$, we have
$G_k(v+\lambda)=G_k(v)+\lambda$. Hence $\phi_k,\psi_k$ are
$\Lambda_\omega$-periodic. By \eqref{eq:cocycle},
\begin{equation}\label{eq:local}
 W_s=\max_{0\le i\le s}\max_Q|\phi_i|\le\frac{Ls}{P},\qquad
 H_s^{\rm cyl}=\max_{0\le i\le s}\max_Q|\psi_i|=PK_s .
\end{equation}
When $i\ge k$,
\[
 G_i(v)-G_k(v)=(G_{i-k}-\id)(\widetilde F^k v).
\]
The same identity holds for $k<0$. Swapping the roles of $i$ and $k$
when needed gives, for all $i,k\in\Z$,
\begin{equation}\label{eq:Gdiff}
 |x_i(v)-x_k(v)|\le W_{|i-k|},\qquad
 |y_i(v)-y_k(v)|\le H_{|i-k|}^{\rm cyl}.
\end{equation}

We now turn to the choice of the two orbits. Recall that
\begin{equation}\label{eq:constants}
                c\ge4/\ell,\qquad (B-2)\ell/4>16L+11 .
\end{equation}
Fix $N\ge m=\lceil cP\rceil$, put $T=(B-2)N$, and set
$d=\ell\langle e,e'\rangle/P$. Both $S_pQ$ and $Q$ meet every class
modulo $\Lambda_\omega$. Apply $S_p$ to \eqref{eq:hull} and then
project. This gives
\[
 [0,Td]\subset\conv\phi_T(S_pQ)=\conv\phi_T(Q)=\phi_T(Q),
\]
where we used that $\phi_T$ is periodic and that $Q$ is connected.
Let $z$ maximize and $w$ minimize $\phi_T$ on $Q$. If
$d_k=x_k(z)-x_k(w)$, then
\begin{equation}\label{eq:sep}
              d_T-d_0=\phi_T(z)-\phi_T(w)\ge Td\ge\frac{\ell T}{2P}.
\end{equation}
We are free to translate $z$ and $w$ independently by multiples of
$b_*$. Indeed, replacing $(z,w)$ by $(z+h b_*,w+l b_*)$ adds
$(h-l)\omega$ to every $d_k$, while $d_T-d_0$ stays unchanged.

To estimate the vertical displacements, write
\[
 H=H_{BN}^{\rm cyl},\qquad E=H-H_N^{\rm cyl}.
\]
Multiplying \eqref{eq:gain} by $3P$ gives
$3H\ge4H_N^{\rm cyl}-H_m^{\rm cyl}-8$. Since
$H_N^{\rm cyl}=H-E$, the strict reverse inequality is equivalent to
\begin{equation}\label{eq:record}
                         H_m^{\rm cyl}<H-4E-8 .
\end{equation}
Assume \eqref{eq:record}. It gives $H_N^{\rm cyl}=H-E>0$. Hence we
can choose $j\in\Z$ with $0<|j|\le N$ and $u_*\in Q$ such that
\[
             M_j:=\psi_j(u_*)=\max_Q\psi_j=H_N^{\rm cyl}.
\]
Should this maximum occur with a negative sign at time $i$, use
$\psi_{-i}(\widetilde F^iv)=-\psi_i(v)$ and translate the new base
point into $Q$. For $0\le k\le T$, set
$u=\widetilde F^{-k}u_*$ and $v=\widetilde F^{j-k}u_*$. Then
\begin{equation}\label{eq:excursion}
          y_{k+j}(u)-y_k(u)=M_j,\qquad y_k(v)-y_{k-j}(v)=M_j .
\end{equation}
Indeed, $\widetilde F^ku=\widetilde F^{k-j}v=u_*$, so the cocycle
identity shows that both differences equal $\psi_j(u_*)$, even when
$j<0$.

For $0\le k\le T$, both $k-j$ and $k+j$ lie in
$I=[-N,T+N]\cap\Z$. Since $T+2N=BN$, \eqref{eq:Gdiff} yields
\begin{equation}\label{eq:yrange}
 \max_{i\in I} y_i(v)-\min_{i\in I}y_i(v)\le H
                           \qquad\forall v\in\R^2 .
\end{equation}

\subsection{A common strip for the two orbits}\label{sub:common}
A strip has to satisfy two conditions. For some $\sigma>0$ and every
$0\le k\le T$, its upper boundary must go below $-\sigma$, while its
lower boundary must go above $\sigma$. At $k=0,T$ we also need control
of the horizontal width of a boundary arc. We first construct the strip;
afterwards we push its boundaries inward at these two times.

For $i\in I$, $h\in\R$ and $\epsilon=\pm1$, set
\[
 D_i^\epsilon(h)=\{v\in\R^2:\epsilon y_i(v)\ge h\}.
\]
Thus $D_i^+(h)$ is the inverse image of $y\ge h$ under $G_i$, and
$D_i^-(h)$ is the inverse image of $y\le-h$. Let $U_+$ and $U_-$ be
disjoint nonempty finite unions of upper and lower sets, respectively.
For $U_+$ we take the boundary facing the lower end of the cylinder,
and for $U_-$ the boundary facing the upper end.

Let $\pi:\R^2\to\A=\R^2/\langle\tau\rangle$ be the projection. The
coordinate $w=\exp(y+2\pi\mathrm i x)$ identifies the two-end
compactification $\widehat\A$ with the sphere, with $p_-=0$ and
$p_+=\infty$. Write
\[
 K_\pm=\pi(U_\pm)\cup\{p_\pm\},\qquad
 R_\pm=\text{the component of }\widehat\A\setminus K_\pm
                    \text{ containing }p_\mp .
\]
Define
\begin{equation}\label{eq:boundary}
 \Gamma_\pm=\pi^{-1}(\partial R_\pm),\qquad
 \mathcal A_0=\overline{R_+}\cap\overline{R_-},\qquad
 S(U_+,U_-)=\pi^{-1}(\mathcal A_0).
\end{equation}

\begin{lem}\label{lem:strip}
The sets $\Gamma_+$ and $\Gamma_-$ are disjoint $\tau$-invariant
proper lines contained in $\partial U_+$ and $\partial U_-$,
respectively. They bound the closed strip $S(U_+,U_-)$.
Moreover, for every $k\in I$,
\begin{equation}\label{eq:extrema}
 \min_{\Gamma_+}y_k=\min_{U_+}y_k,\qquad
 \max_{\Gamma_-}y_k=\max_{U_-}y_k .
\end{equation}
If $U_\pm\subseteq U'_\pm$ and $U'_+\cap U'_-=\varnothing$, then
\[
             S(U'_+,U'_-)\subseteq S(U_+,U_-).
\]
If, in addition, $(U_+-b_*)\cap U_-=\varnothing$, then for every
$v\in\R^2$ there exists $l\in\Z$ such that
\[
             v+lb_*\in\inter S(U_+,U_-).
\]
\end{lem}

\begin{proof}
Since $G_i$ commutes with $\tau$ and
$|y_i(v)-v_2|\le H_{|i|}^{\rm cyl}$ by \eqref{eq:Gdiff},
the induced homeomorphism of $\A$ extends to a homeomorphism
$\widehat G_i$ of $\widehat\A$ fixing $p_+$ and $p_-$.

Write $U_+=\bigcup_{r=1}^d D_{i_r}^+(h_r)$. In the plane
$\widehat\A\setminus\{p_+\}$, let
\[
 E_r=\widehat G_{i_r}^{-1}
       \bigl(\{w:|w|\le e^{h_r}\}\bigr).
\]
Each $E_r$ is a closed topological disk containing $p_-$
in its interior, and
\[
          \widehat\A\setminus K_+
          =\bigcap_{r=1}^d\inter E_r.
\]
By Constantin and Kolev \cite[Proposition~2.4]{CK},
$\overline{R_+}$ is a closed Jordan disk. Since
$\overline{R_+}\subseteq E_r$ for every $r$, we have
\[
 R_+\subseteq\inter\overline{R_+}
     \subseteq\bigcap_{r=1}^d\inter E_r.
\]
The middle set is connected and contains $p_-$, so
$R_+=\inter\overline{R_+}$. The same argument in the coordinate
$1/w$ applies to $R_-$.

Let $D_\pm=\widehat\A\setminus R_\pm$. These are closed Jordan
disks containing $p_\pm$ in their respective interiors.
Each $K_\pm$ is connected, being a finite union of closed disks
containing $p_\pm$. Moreover, $K_+\cap K_-=\varnothing$ since
$U_+$ and $U_-$ are disjoint and $\tau$-invariant. Hence
$K_-\subset R_+$, and consequently $D_+\cap K_-=\varnothing$.
As $D_+$ is connected and contains $p_+$, it follows that
\[
                 D_+\subset R_-.
\]
In particular, $D_+\cap D_-=\varnothing$. By the
Jordan--Sch\"onflies theorem,
\[
 \mathcal A_0
 =\widehat\A\setminus
   \bigl(\inter D_+\cup\inter D_-\bigr)
\]
is a closed annulus with boundary components $\partial R_+$
and $\partial R_-$ (Figure~\ref{fig:annulus}).

\begin{figure}[htbp]
\centering
\includegraphics[width=0.94\linewidth]{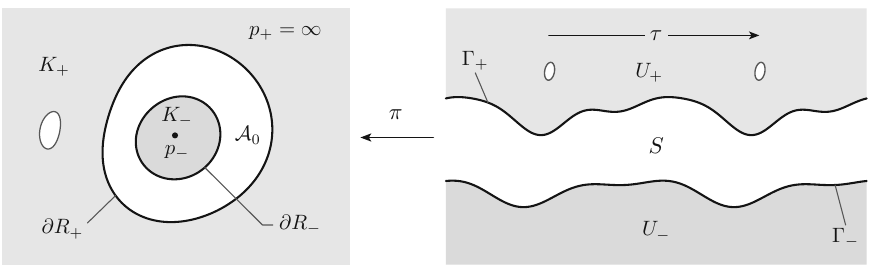}
\caption{The annulus $\mathcal A_0$ and its lift $S$. The white oval on
the left represents a component of $\widehat\A\setminus K_+$ different from $R_+$.}
\label{fig:annulus}
\end{figure}

Both boundary circles separate $p_-$ from $p_+$ and hence
have winding number $\pm1$ about the origin. Choosing the
orientation suitably, a parametrization of $\mathcal A_0$
lifts to a homeomorphism
\[
 \chi:\R\times[0,1]\longrightarrow S(U_+,U_-),\qquad
 \chi(s+1,t)=\tau\chi(s,t).
\]
Indeed, the points $\chi(s+n,t)$, $n\in\Z$, exhaust the fibre
of $\pi(\chi(s,t))$ without repetition. Since
$\pr_1\chi(s,t)-s$ and $\pr_2\chi(s,t)$ are periodic in $s$,
both are bounded. Thus $\Gamma_\pm$ are $\tau$-invariant
proper lines. The inclusion $\Gamma_\pm\subset\partial U_\pm$
follows from $\partial R_\pm\subset\partial K_\pm$.

We next prove \eqref{eq:extrema}. Fix $k\in I$. For
$v\in D_{i_r}^+(h_r)$, \eqref{eq:yrange} gives
\[
             y_k(v)\ge y_{i_r}(v)-H\ge h_r-H.
\]
Thus $G_kU_+$ is bounded below in height. Since it is closed
and $\tau$-invariant, its second coordinate attains a minimum
at some $u_0=(\xi_0,\eta_0)$ with $0\le\xi_0\le1$.
The vertical ray
\[
             \{(\xi_0,\eta):\eta<\eta_0\}
\]
is disjoint from $G_kU_+$ and approaches $p_-$ in the cylinder.
Its projection therefore lies in $\widehat G_k(R_+)$.
As $\pi(u_0)\in\widehat G_k(K_+)$, we obtain
\[
 \pi(u_0)\in\partial\widehat G_k(R_+),
 \qquad u_0\in G_k\Gamma_+.
\]
This proves $\min_{\Gamma_+}y_k=\min_{U_+}y_k$.
Considering the upward vertical ray from a highest point
of $G_kU_-$ gives the second equality.

If $U_\pm\subseteq U'_\pm$, then $K_\pm\subseteq K'_\pm$.
By the definition of the components containing $p_\mp$,
we have $R'_\pm\subseteq R_\pm$. The inclusion of the strips
now follows from \eqref{eq:boundary}.

Finally, suppose that $(U_+-b_*)\cap U_-=\varnothing$.
Translation by $-b_*$ induces a homeomorphism of $\widehat\A$
fixing both ends. Applying the inclusion $D_+\subset R_-$
proved above to the pair $U_+-b_*$ and $U_-$ yields
\[
                       D_+-b_*\subset R_-.
\]
For $v\in\R^2$, let
\[
 l=\max\{n\in\Z:\pi(v+nb_*)\in R_+\}.
\]
Such an integer exists since $R_+$ contains a neighbourhood
of $p_-$ and is disjoint from a neighbourhood of $p_+$.
By the choice of $l$,
\[
 \pi(v+lb_*)\in R_+,\qquad
 \pi(v+(l+1)b_*)\in D_+.
\]
Consequently,
\[
 \pi(v+lb_*)\in R_+\cap(D_+-b_*)
        \subset R_+\cap R_-=\inter\mathcal A_0,
\]
which proves the last assertion.
\end{proof}

Recall that $M_j=H-E$. Let
\begin{equation}\label{eq:levels}
 a=H/2+1,\qquad D=a+E+2,\qquad
 \sigma=M_j-D-1=H/2-2E-4.
\end{equation}
Then $2a-1>H$, $a+1-M_j=D-H-1$ and, by \eqref{eq:record},
$2\sigma>H_m^{\rm cyl}$. For $h\ge a$ let
\[
 U_\epsilon(h)=\bigcup_{i\in I}D_i^\epsilon(h),\qquad
 S(h)=S(U_+(h),U_-(h)).
\]
Recall that $b_*=(\omega,1)$ and $y_i(v+b_*)=y_i(v)+1$.
Hence
\[
 U_+(a)\subseteq U_+(a)-b_*
      =\bigcup_{i\in I}D_i^+(a-1).
\]
Both sets are disjoint from $U_-(a)$ by \eqref{eq:yrange},
since $2a-1>H$. Denote the boundary lines of $S(h)$ by
$\Gamma_\pm(h)$.

For $0\le k\le T$ and $\epsilon=\pm1$, we have
\begin{equation}\label{eq:translate}
 h-H\le\min_{U_\epsilon(h)}\epsilon y_k
 \le\min_{D_{k+\epsilon j}^\epsilon(h)}\epsilon y_k
 <h+1-M_j.
\end{equation}
The first two inequalities follow from \eqref{eq:yrange}
and $k+\epsilon j\in I$. For the last inequality, take
$v_+=u$ and $v_-=v$ as in \eqref{eq:excursion}. Then
\[
 \epsilon y_k(v_\epsilon)
 =\epsilon y_{k+\epsilon j}(v_\epsilon)-M_j.
\]
Translating $v_\epsilon$ by an integer multiple of $b_*$
preserves this identity, so we may assume that
$h\le\epsilon y_{k+\epsilon j}(v_\epsilon)<h+1$.
Thus $v_\epsilon\in D_{k+\epsilon j}^\epsilon(h)$ and
$\epsilon y_k(v_\epsilon)<h+1-M_j$, as required.

Set $S=S(D)$, $\Gamma_\pm=\Gamma_\pm(D)$, and $S_k=G_kS$.
Apply \eqref{eq:extrema} and \eqref{eq:translate} with $h=D$. This
gives
\begin{equation}\label{eq:tips}
 p_k:=\min_{\Gamma_+}y_k<-\sigma,\qquad
 q_k:=\max_{\Gamma_-}y_k>\sigma\qquad\forall\,0\le k\le T .
\end{equation}

At the two times $k=0$ and $k=T$, we need the extreme heights to be
attained on a prescribed level curve. To arrange this, lower the
threshold from $D$ to $a$ at a single time for each sign. Define
\begin{equation}\label{eq:barriers}
 \begin{aligned}
 U_\epsilon^{[k]}&=U_\epsilon(D)\cup D_{k+\epsilon j}^\epsilon(a),\\
 S^{[k]}&=S(U_+^{[k]},U_-^{[k]}),\qquad B_k=G_k S^{[k]} .
 \end{aligned}
\end{equation}
Let $\Gamma_\pm^{[k]}$ denote the two boundary lines of $S^{[k]}$.
By \eqref{eq:translate},
\[
 \min_{D_{k+\epsilon j}^\epsilon(a)}\epsilon y_k
 <a+1-M_j=D-H-1<D-H\le\min_{U_\epsilon(D)}\epsilon y_k .
\]
Thus the minimum over the enlarged union is attained on the added set.
It cannot be attained in the interior, since $G_k$ is open.
Consequently,
\begin{equation}\label{eq:contact}
 v\in U_\epsilon^{[k]},\quad
 \epsilon y_k(v)=\min_{U_\epsilon^{[k]}}\epsilon y_k
       \quad\Longrightarrow\quad \epsilon y_{k+\epsilon j}(v)=a .
\end{equation}

\begin{figure}[htbp]
\centering
\includegraphics[width=0.94\linewidth]{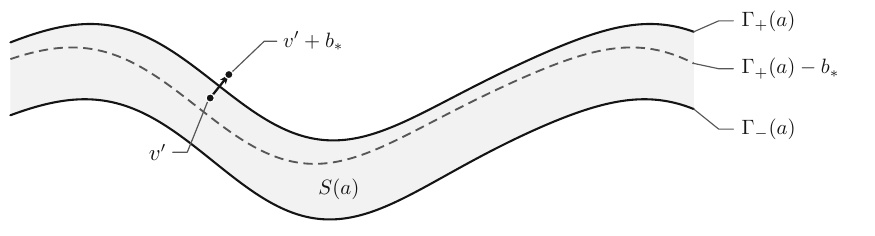}
\caption{The translate $v'$ lies below $\Gamma_+(a)$ and on or above
$\Gamma_+(a)-b_*$. In particular, $v'$ lies in the interior of $S(a)$.}
\label{fig:lifts}
\end{figure}

It remains to choose the same lifts at the two times. Since
$U_\epsilon(D)\subset U_\epsilon^{[k]}\subset U_\epsilon(a)$,
Lemma~\ref{lem:strip} gives $S(a)\subset S^{[k]}\subset S$ for
both $k=0,T$. Apply its last assertion to $U_\pm(a)$, translating
$z,w$ independently by integer multiples of $b_*$
(Figure~\ref{fig:lifts}). By \eqref{eq:sep} the new lifts satisfy
\begin{equation}\label{eq:pair}
 z,w\in S(a)\subset S^{[0]}\cap S^{[T]}\subset S,\qquad
 d_T-d_0\ge\ell T/(2P).
\end{equation}

\subsection{Crosscuts and horizontal displacement}\label{sub:cut}
Call a \emph{crosscut} of $S_k$ a simple arc whose two endpoints lie on
the two boundary lines of $S_k$, with all other points in $\inter S_k$.
We use two crosscuts and compare the number of their translates that
separate $G_kz$ from $G_kw$.

\begin{figure}[htbp]
\centering
\includegraphics[width=0.97\linewidth]{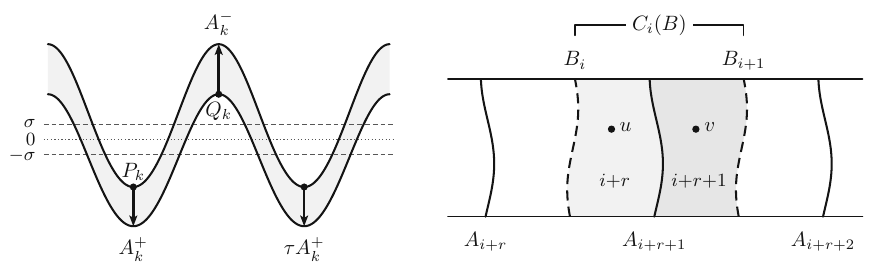}
\caption{The cuts $A_k^+$ and $A_k^-$ lie below $-\sigma$ and above
$\sigma$, respectively. On the right, $I_B(u)=I_B(v)=i$,
$I_A(u)=i+r$ and $I_A(v)=i+r+1$.}
\label{fig:cuts}
\end{figure}

Choose $P_k\in G_k\Gamma_+$ and $Q_k\in G_k\Gamma_-$ with
$(P_k)_2=p_k$ and $(Q_k)_2=q_k$, as in \eqref{eq:tips}.
The downward ray from $P_k$ meets $G_k\Gamma_-$; this curve separates
$P_k$ from the lower end. By minimality of $p_k$, the ray cannot meet
$G_k\Gamma_+$ again. Let $A_k^+$ be the closed segment from $P_k$ to
its first intersection with $G_k\Gamma_-$. Its open part lies below
$G_k\Gamma_+$ and above $G_k\Gamma_-$, so $A_k^+$ is a crosscut. The
upward ray from $Q_k$ defines $A_k^-$ in the same way. The sign records
the boundary from which the construction starts
(Figure~\ref{fig:cuts}). Hence
\begin{equation}\label{eq:cuts}
 A_k^+\subset\{y<-\sigma\},\qquad A_k^-\subset\{y>\sigma\}.
\end{equation}

To order the translates of a crosscut, we use the two ends of $S_k$.
The parametrization $\chi_k=G_k\circ\chi$ of $S_k$ obeys
$\chi_k(s+1,t)=\tau\chi_k(s,t)$. Hence $\pr_1\chi_k(s,t)-s$ is
bounded. So the ends $s\to\pm\infty$ correspond to $x\to\pm\infty$,
even when the boundaries fold. If we adjoin the two ends, we get a
closed disk. For instance, in strip parameters one may use
\[
 (s,t)\longmapsto\bigl(\tanh s,(2t-1)/\cosh s\bigr),
\]
whose image is the closed unit disk with $(\pm1,0)$ removed. A
crosscut has one endpoint on each open semicircle. The disk crosscut
theorem, obtained by adjoining either boundary arc and applying the
Jordan curve theorem, separates the two ends. After the two end points
are removed, two connected regions remain. Denote them by
$\mathcal L(A)$ and $\mathcal R(A)$; they contain the left and right
tails, respectively.

For disjoint crosscuts write $A<B$ if $B\subset\mathcal R(A)$.
This is the order of the endpoints on either boundary oriented by
increasing $s$. In fact a disjoint cut is connected and lies entirely
on the side of either endpoint. If $A<B$, then
\[
 \mathcal L(A)\cup A\subset\mathcal L(B),\qquad
 B\cup\mathcal R(B)\subset\mathcal R(A).
\]
Indeed, $\mathcal L(A)\cup A$ is connected, disjoint from $B$ and
contains a left tail. The second follows by reversing the order. If the translates $A_i=\tau^i A$, $i\in\Z$,
are pairwise disjoint, then $A_i<A_{i+1}$. Compactness of $A$
implies that $A_i$ tends to the corresponding end as $i\to\pm\infty$.

\begin{defn}
For a crosscut $A$ with disjoint translates let
\[
 I_A(u)=\max\{i\in\Z:u\in A_i\cup\mathcal R(A_i)\},\qquad
 C_i(A)=\{u\in S_k:I_A(u)=i\}.
\]
The order of the translates and their convergence to the two ends
ensure that the maximum exists. Thus $C_i(A)$ is the region between
$A_i$ and $A_{i+1}$, including $A_i$ and excluding $A_{i+1}$, and
$I_A(\tau^l u)=I_A(u)+l$ for every $l\in\Z$.
\end{defn}

\pdfbookmark[3]{Lemma 4.3. Two index estimates}{proof.index}
\begin{lem}\label{lem:order}
Suppose the translates of $A$ are pairwise disjoint.
If the same holds for $B$ and $\tau^iB\cap A_j=\varnothing$
for all $i,j\in\Z$, then
\begin{equation}\label{eq:order}
 |(I_A(u)-I_A(v))-(I_B(u)-I_B(v))|\le1\qquad\forall\,u,v\in S_k .
\end{equation}
If $A$ is vertical and $C\subset S_k$ is nonempty and connected with
$b=\osc_C\pr_1<\infty$, where $\osc_C g=\sup_{u,v\in C}|g(u)-g(v)|$,
then
\begin{equation}\label{eq:width}
 \osc_C I_A\le b+1,\qquad \osc_C(I_A-\pr_1)\le 2b+1 .
\end{equation}
\end{lem}

\begin{figure}[htbp]
\centering
\includegraphics[width=0.89\linewidth]{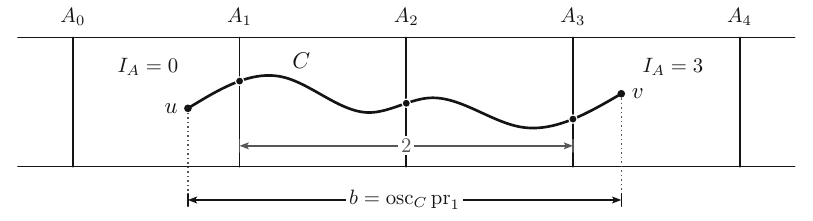}
\caption{Here $I_A(u)=0$ and $I_A(v)=3$. The set $C$ meets $A_1$ and $A_3$,
so its horizontal width $b$ is at least $2$.}
\label{fig:count}
\end{figure}

\begin{proof}
Since $B$ is connected and avoids every $A_j$, it must lie between two
consecutive translates. Thus there is a unique $r\in\Z$ such that
$A_r<B<A_{r+1}$. Translating by $i$ and $i+1$ gives
\[
 A_{i+r}<B_i<A_{i+r+1}<B_{i+1}<A_{i+r+2}.
\]
Hence $C_i(B)\subset C_{i+r}(A)\cup C_{i+r+1}(A)$, with points on
$B_i$ and $A_{i+r+1}$ included. Consequently,
\[
 I_A(u)-I_B(u)\in\{r,r+1\},\qquad\forall\,u\in S_k.
\]
Taking the difference of the values at $u$ and $v$ proves
\eqref{eq:order}.

For \eqref{eq:width}, assume now that $A$ is vertical, and take
$u,v\in C$ with indices $i<j$. For every $l$ satisfying $i<l\le j$,
\[
 u\in\mathcal L(A_l),\qquad v\in A_l\cup\mathcal R(A_l).
\]
Thus either $v\in A_l$, or $A_l$ separates $u$ from $v$. In either
case, connectedness gives $C\cap A_l\ne\varnothing$. In particular,
$C$ meets both $A_{i+1}$ and $A_j$, whose horizontal separation is
$j-i-1$ (Figure~\ref{fig:count}). Therefore
\[
 \begin{aligned}
 j-i-1\le b\quad&\Longrightarrow\quad |I_A(v)-I_A(u)|\le b+1,\\
 \osc_C(I_A-\pr_1)&\le\osc_C I_A+\osc_C\pr_1\le (b+1)+b .
 \end{aligned}\qedhere
\]
\end{proof}

\pdfbookmark[3]{Change of index along the two orbits}{proof.order}
Apply Lemma~\ref{lem:order} to all cuts lying in the same strip
$S=S_0$. Let
\[
 \widehat A_k^\pm=G_k^{-1}A_k^\pm,\qquad
 \Delta_k^\pm=I_{\widehat A_k^\pm}(z)-I_{\widehat A_k^\pm}(w).
\]
The map $G_k:S\to S_k$ preserves the two ends and commutes with
$\tau$. By the definition of the index,
\[
 I_{\widehat A_k^\pm}(v)=I_{A_k^\pm}(G_kv),\qquad\forall\,v\in S .
\]
Fix $0\le k,l\le T$ with $|k-l|\le m$. No translate of
$\widehat A_l^-$ can meet $\widehat A_k^+$. Otherwise, at a common
point $v$, \eqref{eq:cuts} and \eqref{eq:Gdiff} would give
\[
       2\sigma<y_l(v)-y_k(v)\le H_m^{\rm cyl}<2\sigma .
\]
This uses $y_l(\tau^i v)=y_l(v)$. Within each family the translates
are pairwise disjoint: at any fixed time their images are vertical
segments on distinct lines. Equation \eqref{eq:order} now yields
\[
             |\Delta_k^+-\Delta_l^-|\le1,\qquad
             |\Delta_k^--\Delta_l^+|\le1 .
\]

Now alternate the signs. Let $n=\lceil T/m\rceil$,
$k_i=\min\{im,T\}$ for $0\le i\le n$, and take $\epsilon_i=+$ for
even $i$ and $\epsilon_i=-$ for odd $i$. Each step has length at most
$m$. Hence
\begin{equation}\label{eq:alternate}
 |\Delta_T^{\epsilon_n}-\Delta_0^+|
 \le\sum_{i=0}^{n-1}
 |\Delta_{k_{i+1}}^{\epsilon_{i+1}}-\Delta_{k_i}^{\epsilon_i}|
 \le n\le T/m+1 .
\end{equation}

\subsection{The index and the horizontal displacement}\label{sub:compare}
To compare the index differences $\Delta_k^\pm$ with $d_k$ at
$k=0,T$, we use the smaller strips $B_k=G_k S^{[k]}\subset S_k$.
By \eqref{eq:pair}, both $G_kz$ and $G_kw$ belong to $B_k$. We
shall use \eqref{eq:contact} to bound the horizontal width of a
fundamental arc on each boundary line of $B_k$.
\pdfbookmark[3]{Lemma 4.4. Horizontal displacements}{proof.width}
\begin{lem}\label{lem:arc}
For either choice of sign,
\begin{equation}\label{eq:read}
 |d_k-\Delta_k^\pm|\le 5+8W_N\qquad\forall\, k\in\{0,T\}.
\end{equation}
\end{lem}
\begin{proof}
Fix $k\in\{0,T\}$ and let $\Gamma=G_k\Gamma_+^{[k]}$,
$U=G_kU_+^{[k]}$ and $T_+=G_{k+j}G_k^{-1}$.
By Lemma~\ref{lem:strip}, choose $P'_0\in\Gamma$ of height
$p'=\min_U\pr_2$. Parametrize $\Gamma$ by $\gamma$ with
$\gamma(0)=P'_0$ and $\gamma(s+1)=\tau\gamma(s)$. Write
$P'_i=\gamma(i)$ and $J_i=\gamma([i,i+1])$.
By \eqref{eq:contact} and equivariance,
\[
 T_+P'_i=(\xi_i,a),\qquad \xi_i=\xi_0+i,\qquad
 T_+^{-1}\{y\ge a\}=G_kD_{k+j}^+(a)\subset U.
\]

By minimality of $p'$, the downward ray from $P'_i$ meets
$\Gamma$ only at $P'_i$. For the other half of $L_i$, we
pull back the upward ray from $T_+P'_i$ (Figure~\ref{fig:rays}).
With $e_2=(0,1)$, let
\begin{equation}\label{eq:line}
 L_i=\{P'_i-se_2:s\ge0\}\cup
     T_+^{-1}\{T_+P'_i+se_2:s\ge0\}.
\end{equation}
Apart from $P'_i$, the second ray lies in $\inter U$,
strictly above $y=p'$ and disjoint from $\Gamma$.
It tends to the upper end since $T_+$ changes height by at
most $H_N^{\rm cyl}$ by \eqref{eq:Gdiff}. Hence $L_i$ is a
proper simple line with $L_i\cap\Gamma=\{P'_i\}$.

\begin{figure}[htbp]
\centering
\includegraphics[width=0.98\linewidth]{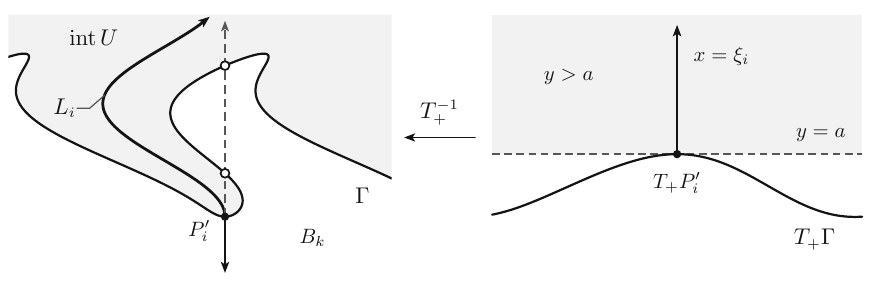}
\caption{The upward vertical ray from $P'_i$ meets $\Gamma$ again at
the open circles. The pullback of the ray from $T_+P'_i$ meets
$\Gamma$ only at $P'_i$.}
\label{fig:rays}
\end{figure}

Since $|j|\le N$, \eqref{eq:Gdiff} gives
$|(T_+v)_1-v_1|\le W_N$. On the second ray we have
$(T_+v)_1=\xi_i$, while on the first ray $v_1=(P'_i)_1$. Therefore
\[
                L_i\subset[\xi_i-W_N,\xi_i+W_N]\times\R .
\]
The two open half-planes outside this band lie on opposite sides of
$L_i$. To see this, take a horizontal line below $p'$. It crosses
$L_i$ exactly once, on the vertical ray. Applying the Jordan curve
theorem to $L_i\cup\{\infty\}$, the two sides of this transverse
crossing lie in different components. Each half-plane is connected
and contains one of the two tails of the horizontal line.

Because $\pr_1\gamma(s)-s$ is bounded, $\gamma((i,\infty))$ reaches
the right half-plane. It does not meet $L_i$, and hence cannot enter
the left half-plane. The same argument, run in reverse for
$\gamma((-\infty,i+1))$ and $L_{i+1}$, and followed by taking
closures, gives (Figure~\ref{fig:bands})
\begin{equation}\label{eq:arcwidth}
 J_i\subset[\xi_i-W_N,\xi_{i+1}+W_N]\times\R,\qquad
                  \osc_{J_i}\pr_1\le1+2W_N .
\end{equation}

\begin{figure}[htbp]
\centering
\includegraphics[width=0.96\linewidth]{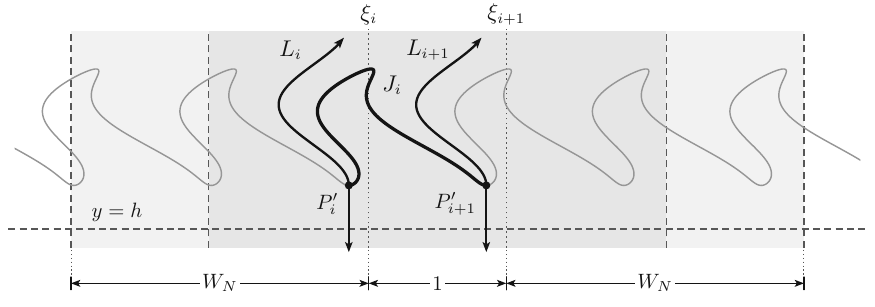}
\caption{The line $y=h<p'$ meets $L_i$ and $L_{i+1}$ once each.
The outer edges of their bands bound the horizontal projection of $J_i$.}
\label{fig:bands}
\end{figure}

For the lower boundary, choose a highest point $Q'_0$. Let $J'_i$ be
the arc from $Q'_i=\tau^iQ'_0$ to $Q'_{i+1}$. In the coordinate $-y$,
\eqref{eq:contact} gives the same level $a$ at time $k-j$. Repeating
the preceding argument with $G_{k-j}G_k^{-1}$ in place of $T_+$ yields
$\osc_{J'_i}\pr_1\le1+2W_N$.

Let $R$ be the first point of the lower boundary on the downward ray
from $P'_0$, and choose $l$ so that $R\in J'_l$. As with the
crosscuts in Section~\ref{sub:cut}, we have
$[P'_0,R]\subset B_k$. Hence
\[
 C=J_0\cup[P'_0,R]\cup J'_l,\qquad
 \osc_C\pr_1\le\osc_{J_0}\pr_1+\osc_{J'_l}\pr_1\le2+4W_N ,
\]
because both projected arcs contain $(P'_0)_1$.

By \eqref{eq:pair}, $u=G_kz$ and $v=G_kw$ lie in $B_k$. From each
point draw a vertical ray to its first boundary point; if the point is
already on the boundary, use a segment of length zero. Both segments
lie in $B_k$, whose height is bounded. Translate each segment by an
integer power of $\tau$ so that its boundary endpoint lies in $J_0$ or
$J'_l$. This is possible because the translates cover the respective
boundary lines. Adding the two translated segments to $C$ produces a
connected set $C_0\subset B_k$ with $\pr_1 C_0=\pr_1 C$
(Figure~\ref{fig:width}).

\begin{figure}[!tbp]
\centering
\includegraphics[width=0.98\linewidth]{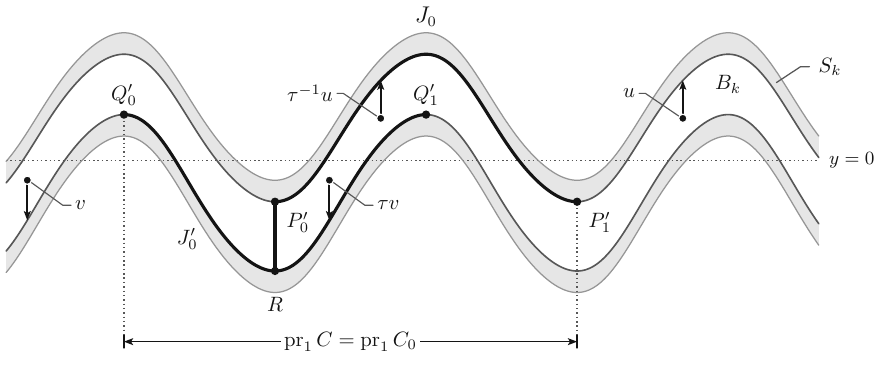}
\caption{Here $R\in J'_0$. The segments from $\tau^{-1}u$ to $J_0$
and from $\tau v$ to $J'_0$ do not enlarge $\pr_1 C$.}
\label{fig:width}
\end{figure}

For $A=A_k^\pm$ the function $I_A-\pr_1$ is $\tau$-periodic.
Since $C_0$ contains translates of both $u$ and $v$, \eqref{eq:width}
gives
\[
 \begin{aligned}
 |\Delta_k^\pm-d_k|
 &=|(I_A-\pr_1)(u)-(I_A-\pr_1)(v)|\\
 &\le\osc_{C_0}(I_A-\pr_1)\le 2(2+4W_N)+1=5+8W_N .
 \end{aligned}\qedhere
\]
\end{proof}

\pdfbookmark[3]{Proof of Proposition 4.1}{proof.increase}
\begin{proof}[Proof of Proposition~\ref{prop:increase}]
Under \eqref{eq:record}, the same lifts $z,w$ satisfy
\eqref{eq:pair}, \eqref{eq:alternate} and \eqref{eq:read}. Thus
\[
 \begin{aligned}
 \frac{\ell T}{2P}
 &\le d_T-d_0\\
 &\le |d_T-\Delta_T^{\epsilon_n}|
      +|\Delta_T^{\epsilon_n}-\Delta_0^+|+|\Delta_0^+-d_0|\\
 &\le 2(5+8W_N)+T/m+1\le 16LN/P+11+\ell T/(4P),
 \end{aligned}
\]
where we used \eqref{eq:local} and $m\ge4P/\ell$. Subtracting
$\ell T/(4P)$ and multiplying by $P/N$ gives
\[
 (B-2)\frac\ell4=\frac{\ell T}{4N}\le16L+11P/N\le16L+11,
\]
contrary to \eqref{eq:constants}. This proves \eqref{eq:gain}.
\end{proof}

\section{A bound independent of the slope}\label{sec:finish}
The proof of Theorem~\ref{th:normal} uses rational directions to
approximate $e$. For each such direction, Proposition~\ref{prop:increase}
controls the deviation in the normal direction. How long this control
remains useful depends on how accurately the direction is approximated.

Return to the coordinates of Section~\ref{sec:fixed}. In this section,
$c\ge1$ and the integer $B\ge 16$ may be any constants satisfying
\eqref{eq:constants}. We also allow $L$ to be any upper bound for
$1+\sup_z|V_1(z)|$. Set
\[
          D=2L(c+1),\qquad \lambda=3/4.
\]
For a primitive vector $p$, keep the notation of Section~\ref{sec:cyl}:
\[
 P=|p|,\qquad e'=p/P,\qquad \nu'=(e')^\perp,\qquad
 m=\lceil cP\rceil .
\]
Throughout this section we assume $\langle e,e'\rangle\ge1/2$.

\subsection{Comparison of the normal components}
Both $K_n$ and $H_n$ are maxima over the same pairs $(k,z)$. Hence
\eqref{eq:cocycle} gives
\begin{equation}\label{eq:tilt}
 |K_n-H_n|
 \le\max_{0\le k\le n}\sup_z|\langle V_k(z),\nu'-\nu\rangle|
 \le Ln|\nu'-\nu|=:E_n(p).
\end{equation}
Now fix $p$. Apply \eqref{eq:gain} successively at
$n,Bn,\ldots,B^{s-1}n$. This yields
\[
 K_n\le (1-\lambda^s)(K_m+8/P)+\lambda^s K_{B^s n}
                         \qquad\forall\, n\ge m,\ s\ge1 .
\]
We shall need the factor $1-\lambda^s$ in front of $K_m$ when the
same estimate is applied to different vectors.

\begin{lem}\label{lem:step}
Let $n\ge m$ and let $s\ge1$ be an integer.
If $P\ge B^{s-1}$ and $B^s E_n(p)\le DB$, then
\begin{equation}\label{eq:increment}
      H_n\le (1-\lambda^s)H_m+\lambda^s\bigl(H_{B^s n}+2DB\bigr).
\end{equation}
\end{lem}

\begin{proof}
By \eqref{eq:tilt} and the preceding inequality,
\[
\begin{aligned}
 H_n
 &\le K_n+E_n(p)\\
 &\le (1-\lambda^s)(K_m+8/P)
       +\lambda^s K_{B^sn}+E_n(p)\\
 &\le (1-\lambda^s)H_m+\lambda^s H_{B^sn}\\
 &\quad +(1-\lambda^s)(E_m(p)+8/P)
       +\lambda^s E_{B^sn}(p)+E_n(p).
\end{aligned}
\]
Since $m\le n$ and $E_j(p)=Lj|\nu'-\nu|$, we have
$E_m(p)\le E_n(p)$ and $E_{B^sn}(p)=B^sE_n(p)$.
The assumptions on $p$ give
\[
 E_n(p)\le DB^{1-s},\qquad
 \frac8P\le 8B^{1-s}\le 2DB^{1-s},
\]
where we used $D=2L(c+1)\ge4$. Hence
\[
\begin{aligned}
 H_n-(1-\lambda^s)H_m-\lambda^s H_{B^sn}
 &\le 2E_n(p)+\frac8P+\lambda^s B^sE_n(p)\\
 &\le 4DB^{1-s}+\lambda^s DB\\
 &=\lambda^s DB\left(1+\frac4{(B\lambda)^s}\right)\\
 &\le 2\lambda^s DB,
\end{aligned}
\]
since $B\ge16$, $\lambda=3/4$ and $s\ge1$.
This proves \eqref{eq:increment}.

\end{proof}

\subsection{Rational approximation}
To apply Lemma~\ref{lem:step} we choose $p$ so that $m<n$ and the
error in \eqref{eq:tilt} is bounded up to time $B^sn$.

\begin{lem}\label{lem:dir}
For each real $t\ge(c+1)B$ there is a primitive vector $p$ with
$\langle e,e'\rangle\ge1/2$ such that
\begin{equation}\label{eq:dir}
      P\le t/(c+1),\qquad m\le t,\qquad Lt|\nu'-\nu|<D/P .
\end{equation}
\end{lem}

\begin{proof}
A signed permutation of the coordinates preserves lengths, angles, and
the integer lattice. Since $|\nu'-\nu|=|e'-e|$, we can assume
$e=(1,\alpha)/\sqrt{1+\alpha^2}$ with $0\le\alpha\le1$. Let
$d=\lfloor t/(\sqrt2(c+1))\rfloor$. Consider the $d+1$ points
$0,\alpha,\ldots,d\alpha$ modulo one. Either two of them coincide, or
two consecutive points in circular order are at distance at most
$1/(d+1)$. Hence there are integers $q,a$ with
\[
  1\le q\le d,\qquad
  |q\alpha-a|\le\frac1{d+1}<\frac{\sqrt2(c+1)}{t},
\]
and $0\le a\le q$. Dividing by their greatest common divisor preserves
the inequalities. Let $p=(q,a)$ be the resulting pair in lowest terms.
Then $P\le\sqrt2q\le t/(c+1)$, so $m\le(c+1)P\le t$. The two
directions make an angle of at most $\pi/4$. The derivative of
$u\mapsto(1,u)/\sqrt{1+u^2}$ has norm at most one. Therefore
\[
 |\nu'-\nu|\le|\alpha-a/q|<
       \frac{\sqrt2(c+1)}{qt}\le\frac{2(c+1)}{Pt}.\qedhere
\]
Since $D=2L(c+1)$, this proves \eqref{eq:dir}.
\end{proof}

For a fixed primitive vector $p$, the last inequality in
\eqref{eq:dir} is equivalent to $t<{D}/{LP|\nu'-\nu|}$.
We are interested in how large $t$ can be when $P\le R$.
For $R\ge B$, define
\begin{equation}\label{eq:threshold}
 T_R=\max_{\substack{p\in\Z^2\ \mathrm{primitive},\ P\le R\\
                     \langle e,p/P\rangle\ge1/2}}
          \frac{D}{LP|\nu'-\nu|},
\end{equation}
with the convention that $T_R=+\infty$ if $\nu'=\nu$
for some such $p$.

Applying Lemma~\ref{lem:dir} with $t=(c+1)R$, we obtain
a vector $p$ with $P\le R$ and
\[
             (c+1)R<\frac{D}{LP|\nu'-\nu|}\le T_R.
\]
On the other hand, if $T_R<\infty$ and $t\ge T_R$, no vector
of length at most $R$ satisfies \eqref{eq:dir}. Hence every
vector given by Lemma~\ref{lem:dir} at such a time has $P>R$.

\begin{lem}\label{lem:chain}
Let $a\ge1$ be an integer and $R=B^a$. For every integer $N\ge1$,
there exist integers
\[
 1\le n_0<n_1<\cdots<n_J=N,\qquad n_0\le BT_R,
\]
such that $Bn_k\le n_{k+1}$ and
\begin{equation}\label{eq:chain}
 H_{n_{k+1}}\le(1-\lambda^{a+k})H_{n_k}
 +\lambda^{a+k}\bigl(H_{B^{a+k}n_{k+1}}+2DB\bigr)
\end{equation}
for every $0\le k<J$. If $N\le BT_R$, we take $J=0$.
\end{lem}

\begin{proof}
Suppose $N>BT_R$. Starting with $n=N$, apply
Lemma~\ref{lem:dir} with $t=n/B$ whenever $n>BT_R$.
Since $n/B>T_R$, the resulting vector $p$ satisfies
\[
 P>R,\qquad m=\lceil cP\rceil\le\frac nB,\qquad
 E_n(p)=Ln|\nu'-\nu|<\frac{DB}{P}.
\]
Replace $n$ by $m$ and repeat. As the time decreases by
a factor of at least $B$ at each step, the process terminates
after finitely many steps.

List the resulting times in increasing order as
$n_0<n_1<\cdots<n_J=N$, so that
\[
 n_0\le BT_R<n_1,\qquad Bn_k\le n_{k+1}
 \quad\forall\,0\le k<J.
\]
Let $p_k$ be the vector chosen at time $n_{k+1}$ and
$P_k=|p_k|$. Then
\[
 n_k=\lceil cP_k\rceil,\qquad
 E_{n_{k+1}}(p_k)<\frac{DB}{P_k}.
\]

We claim that $P_k>B^{a+k}$ for every $0\le k<J$.
For $k=0$, this follows from $P_0>R=B^a$.
For $k\ge1$, since $n_k\le(c+1)P_k$ and $T_R>(c+1)R$,
we obtain
\[
 P_k\ge\frac{n_k}{c+1}
 \ge\frac{B^{k-1}n_1}{c+1}
 >\frac{B^kT_R}{c+1}
 >B^kR=B^{a+k}.
\]
Consequently,
\[
 B^{a+k}E_{n_{k+1}}(p_k)
 <\frac{B^{a+k}}{P_k}DB<DB.
\]
Applying Lemma~\ref{lem:step} with $n=n_{k+1}$,
$m=n_k$ and $s=a+k$ gives \eqref{eq:chain}.
\end{proof}

\subsection{Proof of Theorem~\ref{th:normal}}
\pushQED{\qed}
Let $M=(c+1)B$ and $T=T_B$. Given $N\ge1$, apply
Lemma~\ref{lem:chain} with $a=1$ to obtain
$n_0<\cdots<n_J=N$, where $n_0\le BT$.
We first reduce $n_0$ to a time at most $M$.

If $T<n\le BT$, apply Lemma~\ref{lem:dir} at $t=T$.
By \eqref{eq:threshold}, $P>B$, so
\[
 m\le T,\qquad E_n(p)\le LBT|\nu'-\nu|<DB/P<D.
\]
If $M<n\le T$, choose a vector attaining the maximum in
\eqref{eq:threshold} for $R=B$. Then $m\le(c+1)P\le M$
and $E_n(p)\le D/P\le D$. When $T=\infty$, we have
$\nu'=\nu$ and $E_n(p)=0$.
In both cases Lemma~\ref{lem:step} applies with $s=1$.
Thus at most two further applications suffice.

Denote the resulting times by $t_0<\cdots<t_d=N$, with
$t_0\le M$. For each $1\le i\le d$, let $s_i$ be the value
of $s$ in \eqref{eq:increment} with $m=t_{i-1}$ and $n=t_i$.
By \eqref{eq:chain}, the sequence $s_1,\ldots,s_d$ consists
of at most two initial copies of $1$ followed by $1,2,\ldots,J$.

Choose $\gamma>0$ so small that $\theta=\lambda B^\gamma<1$.
Let $h_n=H_n/n^\gamma$, $X_\gamma=\sup_{n\ge1}h_n$ and
$A_\gamma=X_\gamma+2DB$. By Proposition~\ref{prop:slow},
$X_\gamma<\infty$. Dividing \eqref{eq:increment} by
$n^\gamma$ gives
\[
 h_n\le(1-\lambda^s)h_m+\theta^s X_\gamma+2DB\lambda^s,
\]
or equivalently,
\begin{equation}\label{eq:deficit}
 A_\gamma-h_n\ge(1-\lambda^s)(A_\gamma-h_m)
              -(\theta^s-\lambda^s)X_\gamma.
\end{equation}

Write $a_i=1-\lambda^{s_i}$ and
$\varepsilon_i=\theta^{s_i}-\lambda^{s_i}$.
Iterating \eqref{eq:deficit} along $t_0,\ldots,t_d$ gives
\[
\begin{aligned}
 A_\gamma-h_N
 &\ge (A_\gamma-h_{t_0})\prod_{i=1}^d a_i
   -X_\gamma\sum_{i=1}^d\varepsilon_i
                     \prod_{j=i+1}^d a_j\\
 &\ge (A_\gamma-h_{t_0})\prod_{i=1}^d a_i
   -X_\gamma\sum_{i=1}^d\varepsilon_i,
\end{aligned}
\]
since $0<a_i<1$ and $\varepsilon_i\ge0$.
Here and below an empty product equals one.

As $1$ occurs at most three times among the $s_i$ and
each larger integer at most once,
\[
 \prod_{i=1}^d a_i\ge(1-\lambda)^2
 \prod_{j=1}^\infty(1-\lambda^j)=:\delta>0,
\]
where positivity follows from $\sum_{j\ge1}\lambda^j<\infty$.
Similarly,
\[
 \sum_{i=1}^d\varepsilon_i
 \le 2(\theta-\lambda)
     +\frac{\theta-\lambda}{(1-\theta)(1-\lambda)}
 =:\eta_\gamma\longrightarrow0
 \qquad\text{as }\gamma\to0^+.
\]
Since $h_{t_0}\le LM=DB/2$, we have
$A_\gamma-h_{t_0}\ge X_\gamma$. Consequently,
\[
 (\delta-\eta_\gamma)X_\gamma
 \le\inf_{N\ge1}(A_\gamma-h_N)
 =A_\gamma-X_\gamma=2DB.
\]
For fixed $n$, letting $\gamma\to0^+$ in
$(\delta-\eta_\gamma)H_n/n^\gamma\le2DB$ yields
$\delta H_n\le2DB$. Hence
\begin{equation}\label{eq:uniform}
                  H_*(f)\le\frac{2DB}{\delta}.
\end{equation}
The same bound holds for negative times by \eqref{eq:cocycle}.

Finally, take $L$ as in \eqref{eq:V},
$c=\max\{1,4/\ell\}$ and $B=\lceil112L/\ell\rceil$.
Since $\ell\le L-1$, we have $B\ge16$ and
$(B-2)\ell/4\ge28L-\ell/2>16L+11$, as required in
\eqref{eq:constants}. Using $c+1\le4(1+1/\ell)$ and
$B\le113L/\ell$ in \eqref{eq:uniform}, we obtain
\[
 H_*(f)\le\frac{4L(c+1)B}{\delta}
 \le\frac{1808}{\delta}(1+\ell)
       \left(\frac L\ell\right)^2.
\]
\popQED

\section{Continuity at irrational slopes}\label{sec:continuity}
We first estimate the error in approximating $H_*(f)$ by
$H_n(f)$ for a suitable finite time $n$. Let $a\ge1$ be an
integer and $R=B^a$. Recall the definition of $T_R$ in
\eqref{eq:threshold}. If $T_R<\infty$, then
\begin{equation}\label{eq:tail}
 0\le H_*(f)-H_{\lfloor BT_R\rfloor}(f)
 \le\frac{\lambda^a}{1-\lambda}\bigl(H_*(f)+2DB\bigr).
\end{equation}
Indeed, for any $N\ge1$, take $n_0<\cdots<n_J=N$ as in
Lemma~\ref{lem:chain}. Subtracting $H_{n_k}$ from both sides
of \eqref{eq:chain} gives
\[
 H_{n_{k+1}}-H_{n_k}
 \le\lambda^{a+k}\bigl(H_*(f)+2DB-H_{n_k}\bigr).
\]
Since $n_0\le\lfloor BT_R\rfloor$ and $H_n$ is nondecreasing,
\[
 \begin{aligned}
 H_N-H_{\lfloor BT_R\rfloor}
 &\le H_N-H_{n_0}
   =\sum_{k=0}^{J-1}(H_{n_{k+1}}-H_{n_k})\\
 &\le \bigl(H_*(f)+2DB\bigr)\sum_{k=0}^{J-1}\lambda^{a+k}\\
 &\le\frac{\lambda^a}{1-\lambda}\bigl(H_*(f)+2DB\bigr).
 \end{aligned}
\]
Taking the supremum over $N$ proves \eqref{eq:tail}.

\pdfbookmark[2]{Proof of the corollary}{proof.cor}
\begin{proof}[\textbf{Proof of the corollary}]
Let $f_j\to f$ uniformly in $\mathcal S_{\ell_0}$.
Choose lifts so that $F_j\to F$ uniformly on $\R^2$.
Indeed, once the uniform distance between $f_j$ and $f$
is less than $1/2$, the nearest integer vector to
$F_j(z)-F(z)$ is unique and locally constant in $z$.
Subtracting this constant vector from $F_j$ gives the
desired lift.

Write $\rho(F_j)=[r_j,r_j+\ell_j e_j]$ and
$\rho(F)=[r,r+\ell e]$, choosing the endpoints so that
$\langle e_j,e\rangle\ge0$. Let $\nu_j=e_j^\perp$,
$\nu=e^\perp$ and
\[
 \alpha_j=\langle r_j,\nu_j\rangle,\qquad
 \alpha=\langle r,\nu\rangle.
\]

The constants in Section~\ref{sec:finish} can be chosen
independently of $j$. Indeed, every rotation vector of $G$
has norm at most $\|G-\id\|_\infty$, and all the segments
have length at least $\ell_0$. We may therefore take
\[
 L=1+2\sup_G\|G-\id\|_\infty,\qquad
 c=\max\{1,4/\ell_0\},\qquad B=\lceil112L/\ell_0\rceil,
\]
where $G$ ranges over $F$ and the $F_j$. By
\eqref{eq:uniform}, $H_*(f),H_*(f_j)\le C_0:=2DB/\delta$.

We first prove that $H_n(f_j)\to H_n(f)$ for each fixed $n$,
without any assumption on the slope. For every $k\ge1$,
\[
 \begin{aligned}
 \bigl|\langle F^kz-z,\nu_j\rangle-k\alpha_j\bigr|
 &\le\|F^k-F_j^k\|_\infty+H_k(f_j)\\
 &\le\|F^k-F_j^k\|_\infty+C_0
 \qquad\forall\,z\in Q.
 \end{aligned}
\]
By \eqref{eq:hull},
\[
 k\rho(F)\subseteq\conv\{F^kz-z:z\in Q\}.
\]
The preceding inequality holds also for convex combinations
of these displacements. Hence
\[
 \sup_{v\in\rho(F)}
 |\langle v,\nu_j\rangle-\alpha_j|
 \le\frac{\|F^k-F_j^k\|_\infty+C_0}{k}.
\]
For fixed $k$, the iterates $F_j^k$ converge uniformly to $F^k$.
It follows that
\[
 \limsup_{j\to\infty}\sup_{v\in\rho(F)}
 |\langle v,\nu_j\rangle-\alpha_j|
 \le\frac{C_0}{k}.
\]
Letting $k\to\infty$ and evaluating at the two endpoints
$r$ and $r+\ell e$, we obtain
\[
 \langle r,\nu_j\rangle-\alpha_j\to0,\qquad
 \ell\langle e,\nu_j\rangle\to0.
\]
Since $\ell>0$ and $\langle e_j,e\rangle\ge0$, we conclude
that $e_j\to e$, $\nu_j\to\nu$ and $\alpha_j\to\alpha$.
Consequently, for each fixed $n$,
\[
 H_n(f_j)=\max_{0\le k\le n}\sup_{z\in Q}
 \bigl|\langle F_j^kz-z,\nu_j\rangle-k\alpha_j\bigr|
 \longrightarrow H_n(f).
\]

We now use the irrationality of the slope of $\rho(F)$
to choose a common time in \eqref{eq:tail}.
Fix an integer $a\ge1$ and let $R=B^a$. None of the finitely
many nonzero integer vectors of length at most $R$ is
parallel to $e$. Thus
\[
 d_R:=\min_{\substack{p\in\Z^2\\0<|p|\le R}}
          \left|e-\frac p{|p|}\right|>0.
\]
For all sufficiently large $j$, we have $|e_j-e|<d_R/2$.
Writing $e'=p/|p|$ and $\nu'=(e')^\perp$, we obtain
\[
 |\nu_j-\nu'|=|e_j-e'|
 \ge |e-e'|-|e_j-e|\ge d_R/2
\]
for every such $p$. By \eqref{eq:threshold},
\[
 T_R(f)\le\frac{D}{Ld_R},\qquad
 T_R(f_j)\le\frac{2D}{Ld_R}.
\]
In particular, the approximating segments $\rho(F_j)$
need not have irrational slope.

Let $b=\lceil2BD/(Ld_R)\rceil$. For $g=f$ and $g=f_j$
we have $b\ge BT_R(g)$. By monotonicity and \eqref{eq:tail},
\[
 \begin{aligned}
 0\le H_*(g)-H_b(g)
 &\le H_*(g)-H_{\lfloor BT_R(g)\rfloor}(g)\\
 &\le\frac{\lambda^a}{1-\lambda}(C_0+2DB)
 =:\varepsilon_a.
 \end{aligned}
\]
Since both errors belong to $[0,\varepsilon_a]$, it follows
that
\[
 |H_*(f_j)-H_*(f)|
 \le |H_b(f_j)-H_b(f)|+\varepsilon_a.
\]
For fixed $a$, the integer $b$ is independent of $j$.
Hence
\[
 \limsup_{j\to\infty}|H_*(f_j)-H_*(f)|
 \le\varepsilon_a.
\]
Letting $a\to\infty$ proves the corollary.
\end{proof}

At a rational slope, $H_*$ can be discontinuous even along
a smooth family of torus diffeomorphisms with a fixed
rotation segment.

\pdfbookmark[2]{Example. Discontinuity at a rational slope}{ex.rational}
\begin{example}
For $0\le t<1/(2\pi)$, let
\[
 g_t(y)=y+t\sin(2\pi y),\qquad
 F_t(x,y)=\left(x+\frac{1-\cos(2\pi y)}2,\,g_t(y)\right).
\]
Since $g_t'(y)\ge1-2\pi t>0$, the maps $F_t$ induce smooth
torus diffeomorphisms $f_t$ isotopic to the identity.

The increasing map $g_t$ fixes every half-integer and hence
preserves each interval $[k/2,(k+1)/2]$, $k\in\Z$. Thus
$|g_t^n(y)-y|\le1/2$, so every rotation vector is horizontal.
The horizontal displacement lies in $[0,1]$ and equals $0$
and $1$ on the invariant lines $y=0$ and $y=1/2$,
respectively. By convexity,
\[
                 \rho(F_t)=[0,1]\times\{0\}.
\]

As $|g_t(y)-y|\le t$, for every fixed $n$ we have
\[
 H_n(f_t)=\max_{0\le k\le n}\sup_y|g_t^k(y)-y|
 \le\min\{nt,1/2\}\longrightarrow0
 \qquad\text{as }t\to0^+.
\]
For $t>0$ and $0<y<1/2$, however, $y<g_t(y)<1/2$.
The iterates $g_t^k(y)$ increase to $1/2$, the only fixed
point of $g_t$ in $(y,1/2]$. Hence
\[
 \frac12-y=\lim_{k\to\infty}(g_t^k(y)-y)
 \le H_*(f_t)\le\frac12.
\]
Letting $y\to0^+$ gives
\[
 H_*(f_t)=\frac12\qquad\forall\,0<t<\frac1{2\pi},
 \qquad H_*(f_0)=0,
\]
where the last equality follows from $g_0=\id$.
Thus $H_*$ is discontinuous at $f_0$.
\end{example}

\noindent \textbf{\large{Acknowledgments}}
We are grateful to Zhe Zhou for helpful discussions.

\end{document}